\documentclass[12pt]{amsart}

\usepackage[a4paper,margin=1in]{geometry}
\usepackage{cmap}
\usepackage[T1]{fontenc}
\usepackage[utf8]{inputenc}
\usepackage{amsmath,amssymb,amsthm,mathtools}
\usepackage{graphicx}
\usepackage{subcaption}
\usepackage{enumitem}
\usepackage{xcolor}
\usepackage{placeins}
\usepackage[colorlinks=true,linkcolor=red!75!black,citecolor=green!50!black,
            urlcolor=blue!60!black]{hyperref}
\hypersetup{
  pdftitle={Common boundaries and internal rays of the immediate basins of
            Newton's method for sin z},
  pdfauthor={Molla Basir Ahamed, Vasudevarao Allu and Sayantan Chakraborty},
  pdfsubject={MSC 2020: 37F10, 37F20, 30D05, 30D30},
  pdfkeywords={Newton's method, transcendental meromorphic functions,
               Julia set, immediate basin,
               B\"ottcher coordinate, internal rays, harmonic measure}}

\graphicspath{{figures/}}
\setlist[enumerate]{label=\textup{(\alph*)},leftmargin=*,itemsep=2pt}

\theoremstyle{plain}
\newtheorem{theorem}{Theorem}[section]
\newtheorem{lemma}[theorem]{Lemma}
\newtheorem{proposition}[theorem]{Proposition}
\newtheorem{corollary}[theorem]{Corollary}

\theoremstyle{definition}

\newtheorem{question}{Question}[section]
\newtheorem{remark}{Remark}[section]

\numberwithin{equation}{section}
\newif\ifshowchanges
\showchangesfalse
\newcommand{\chglinks}{\hypersetup{linkcolor=red,citecolor=red,urlcolor=red}}
\DeclareRobustCommand{\chg}[1]{\ifshowchanges\begingroup\chglinks\textcolor{red}{#1}\endgroup\else#1\fi}
\newcommand{\chgbegin}{\ifshowchanges\begingroup\chglinks\color{red}\fi}
\newcommand{\chgend}{\ifshowchanges\endgroup\fi}
\newcommand{\chgcaption}{\ifshowchanges\chglinks\captionsetup{font={color=red}}\fi}
\DeclareRobustCommand{\chgnote}[1]{\ifshowchanges\ifhmode\unskip\space\fi\begingroup\chglinks\textcolor{red}{\footnotesize[#1]}\endgroup\fi}
\makeatletter
\DeclareRobustCommand{\chgdel}[1]{\ifshowchanges\begingroup\chglinks\color{red}\chg@del#1 \@nil\endgroup\else\ifhmode\unskip\fi\fi}
\def\chg@del#1 #2\@nil{\leavevmode\setbox\z@\hbox{#1}\rlap{\vrule height.58ex depth-.5ex width\wd\z@}\box\z@
  \def\chg@rest{#2}\ifx\chg@rest\@empty\else\ \expandafter\chg@del\chg@rest\@nil\fi}
\newcommand{\chgaddresses}{\enddoc@text\global\let\enddoc@text\relax}
\makeatother
\newcommand{\chgold}[1]{#1}
\ifshowchanges\hypersetup{linkcolor=black}\fi

\makeatletter
\def\@cite#1#2{{\@citestyle[\citeform{#1}\if@tempswa,\nobreakspace\mbox{#2}\fi]}}
\makeatother

\newcommand{\C}{\mathbb{C}}
\newcommand{\Ch}{\widehat{\mathbb{C}}}
\newcommand{\R}{\mathbb{R}}
\newcommand{\Z}{\mathbb{Z}}

\newcommand{\T}{\mathbb{T}}
\newcommand{\D}{\mathbb{D}}

\newcommand{\Nsin}{N_{\sin}}

\DeclareMathOperator{\Sing}{Sing}
\DeclareMathOperator{\Leb}{Leb}%
\renewcommand{\Re}{\operatorname{Re}}
\renewcommand{\Im}{\operatorname{Im}}

\begin{document}

\title[Immediate basins of Newton's method for $\sin z$]{Common boundaries and internal rays of the immediate basins of Newton's method for \boldmath$\sin z$}

\author{Molla Basir Ahamed}
\address{Molla Basir Ahamed, Department of Mathematics, Jadavpur University, Kolkata, West Bengal 700032,
\mbox{India}}
\email{mbahamed.math@jadavpuruniversity.in}

\author{Vasudevarao Allu}
\address{Vasudevarao Allu, Department of Mathematics, Indian Institute of Technology Bhubaneswar, Bhubaneswar, \chg{Odisha} 752050,
	\mbox{India}}
\email{avrao@iitbbs.ac.in}

\author{Sayantan Chakraborty}
\address{Sayantan Chakraborty, Department of Mathematics, Jadavpur University, Kolkata, West Bengal 700032,
\mbox{India}}
\email{chakrabortysayantan51@gmail.com}


\begin{abstract}
	Local connectivity guarantees that internal rays in the immediate basins
	of the Newton map \(N_{\sin}(z)=z-\tan z\) land, but it does not specify
	which rays land together or how adjacent basins meet. We answer these
	questions for the immediate basins \(\mathcal U_k\) of the roots \(k\pi\).
	Using normalized B\"ottcher coordinates, in which the basin dynamics is
	\(w\mapsto w^3\), we show that two distinct rays land together exactly
	when their angles modulo \(1\) form the pair \(\{0,1/2\}\) or one of the
	pairs
	\[
	\left\{\frac{m}{2\cdot3^n},\frac{m+1}{2\cdot3^n}\right\},
	\qquad n\geq1,\quad 0\leq m<2\cdot3^n,\quad m\equiv1\pmod 3.
	\]
	These identifications give an explicit circle-quotient model for the
	spherical boundary of each basin. Independently of local connectivity,
	we show that the spherical closures of \(\mathcal U_k\) and
	\(\mathcal U_{k+1}\) meet exactly along the vertical line
	\(\Re z=(k+\tfrac12)\pi\) together with \(\infty\). In each basin, the	angles of rays landing on this common boundary form a Cantor set of Lebesgue measure zero, so the common boundary has harmonic measure zero in both basins. On the common boundary, the map, extended by fixing \(\infty\), is topologically conjugate to circle doubling. We also determine the largest disk centered at \(k\pi\) and contained in \(\mathcal U_k\): its radius is the unique solution of \(\tan x=2x\) in \((0,\pi/2)\). By affine conjugacy, these conclusions extend to the Newton maps of \(a_1e^{\lambda z}+a_2e^{-\lambda z}\) with	\(a_1a_2\lambda\ne0\), including those of \(\cos z\), \(\sinh z\),	and \(\cosh z\).
\end{abstract}
\maketitle

\section{Introduction}\label{sec:intro}

Let \(f\colon\mathbb C\to\widehat{\mathbb C}\) be a transcendental
meromorphic map, where \(\widehat{\mathbb C}=\mathbb C\cup\{\infty\}\)
denotes the Riemann sphere. The Fatou set \(\mathcal{F}(f)\) is the
largest open subset of \(\mathbb C\) on which every iterate \(f^n\),
\(n\geq 0\), is meromorphic and the family \(\{f^n:n\geq 0\}\)
is normal with respect to the spherical metric. The Julia set of \(f\)
is
\[
\mathcal{J}(f)=\widehat{\mathbb C}\setminus\mathcal{F}(f).
\]
The connected components of \(\mathcal{F}(f)\) are called Fatou components.

For an attracting fixed point \(p\in\mathbb C\) of \(f\), the basin of
attraction is the set of points \(z\in\mathbb C\) for which
\(f^n(z)\in\mathbb C\) for every \(n\geq 0\) and \(f^n(z)\to p\) as
\(n\to\infty\). The connected component of the basin containing \(p\)
is called the immediate basin of attraction of \(p\). We refer to
\cite{Ber93a} for background on the iteration of meromorphic functions.\vspace{1.2mm}

The Newton map of \(\sin z\) is the transcendental meromorphic map
\[
\Nsin(z)=z-\frac{\sin z}{\cos z}=z-\tan z.
\]
Its fixed points are \(k\pi\), \(k\in\mathbb Z\). Since
\[
\Nsin'(z)=1-\sec^2 z=-\tan^2 z,
\]
each fixed point is superattracting. We write \(\mathcal{U}_k\) for the
immediate basin of \(k\pi\). Each \(\mathcal{U}_k\) is simply connected
and unbounded \cite{MS06}.

The Julia set \(\mathcal{J}(\Nsin)\) is locally connected by
\cite[Theorem~C]{BFJK25}. In \cite{AC1}, \chg{this result is discussed} in
connection with the affine conjugacies between \(\Nsin\) and the
Newton maps of \(\cos z\), \(\sinh z\), \(\cosh z\), and
\[
a_1e^{\lambda z}+a_2e^{-\lambda z},
\qquad a_1,a_2,\lambda\in\mathbb C\setminus\{0\}.
\]
Moreover, the boundary of every Fatou component of \(\Nsin\) is locally
connected \chg{by \cite[Proposition~8.3]{BFJK25}; see also}
\cite[Theorem~2.3]{AC1}. We study the geometry of the immediate
basin boundaries and the landing relation of their internal rays.

\begin{question}\label{q:1}
	What is the geometry of \(\partial\mathcal{U}_k\)?
	Specifically, where do the boundaries of \(\mathcal{U}_k\) and
	\(\mathcal{U}_{k+1}\) intersect, and which distinct internal rays
	in \(\mathcal{U}_k\) land at a common point?
\end{question}

We answer Question~\ref{q:1} in Section~\ref{sec:main}.
Theorem~\ref{thm:common} identifies the intersection of the two
adjacent basin boundaries in the finite plane
\chg{(see Figure~\ref{fig:common})}:
\[
\partial\mathcal{U}_k\cap\partial\mathcal{U}_{k+1}\cap\mathbb C
=L_k
:=\left\{z\in\mathbb C:
\operatorname{Re}z=\frac{\pi}{2}+k\pi\right\}.
\]
We prove this identity directly, independently of local connectivity
\chgdel{(see Figure~\ref{fig:common})}. Proposition~\ref{prop:disc} determines
the largest open disc centred at \(k\pi\) and contained in
\(\mathcal{U}_k\), confirming the observation in \cite{CDBSW24}.

Theorem~\ref{thm:model} describes \(\partial\mathcal{U}_k\) by
classifying which internal rays, defined via the Böttcher coordinate,
land at a common point (see \chg{Figures~\ref{fig:rays} and~\ref{fig:lamination}}). The classification
recovers the fact that \(\mathcal{U}_k\) has exactly two accesses to
infinity and exactly two accessible poles
\cite[Example~7.2]{BFJK17}. We also show that the restriction of
\(\Nsin\) to \(L_k\), extended by fixing \(\infty\), is topologically
conjugate to the doubling map on the circle
(Corollary~\ref{cor:doubling}). Finally, \(L_k\) has harmonic measure
zero in both \(\mathcal{U}_k\) and \(\mathcal{U}_{k+1}\)
(Corollary~\ref{cor:harmonic}).\vspace{1.2mm}

Several properties of the basins \(\mathcal{U}_k\) were known before. Each \(\mathcal{U}_k\) is simply connected and unbounded \cite{MS06}. The map \(\Nsin\) has degree three on \(\mathcal{U}_k\), and \(\mathcal{U}_k\) has exactly two accesses to infinity and exactly two accessible poles; moreover, \(\mathcal{U}_k\) lies between the lines \(L_{k-1}\) and \(L_k\), which belong
to \(\mathcal{J}(\Nsin)\) \cite[Example~7.2]{BFJK17}. The Julia set and the boundary of every Fatou component are locally connected
\cite[Theorem~C and Proposition~8.3]{BFJK25}. On the real axis,
Cloutier \emph{et al.} \cite{CDBSW24} determined \(\mathcal{U}_0\cap\R\) and
gave numerical evidence for the inclusion \(D(0,x^*)\subset\mathcal{U}_0\).\vspace{1.2mm}

Our main results describe the common boundaries of the immediate basins
of attraction for the Newton map of $\sin z$ and the behaviour of the
internal rays in these basins. We state them below.
\begin{enumerate}
	\item[\textup{(a).}] Every point of \(L_k\) belongs to
	\(\partial\mathcal{U}_k\cap\partial\mathcal{U}_{k+1}\), and
	\(L_k\cup\{\infty\}\) is the whole intersection of the closures of
	\(\mathcal{U}_k\) and \(\mathcal{U}_{k+1}\) (Theorem~\ref{thm:common}).	Before, only the inclusion \(L_k\subset\mathcal{J}(\Nsin)\) and the accessibility of the pole on \(L_k\) were known. The proof does not use local connectivity.\vspace{1.2mm}

	\item[\textup{(b).}] The inclusion \(D(k\pi,x^*)\subset\mathcal{U}_k\), for
	which \cite{CDBSW24} gives numerical evidence when \(k=0\), is proved (Proposition~\ref{prop:disc}).\vspace{1.2mm}

	\item[\textup{(c).}] The pairs of internal rays of \(\mathcal{U}_k\) that land at a common point are determined. This gives a model of \(\partial\mathcal{U}_k\) as a quotient of the circle, and the number of accesses to every boundary point (Theorem~\ref{thm:model}).\vspace{1.2mm}

	\item[\textup{(d).}] On \(L_k\cup\{\infty\}\), the map \(\Nsin\), extended by fixing \(\infty\), is conjugate to the doubling map by an explicit	homeomorphism (Corollary~\ref{cor:doubling}).\vspace{1.2mm}

	\item[\textup{(e).}] The line \(L_k\) has harmonic measure zero in
	\(\mathcal{U}_k\) and in \(\mathcal{U}_{k+1}\), and the rays landing on it have their angles in a Cantor set of Hausdorff dimension \(\log 2/\log 3\) (Corollary~\ref{cor:harmonic}).
\end{enumerate}

The affine conjugacies established in \cite{AC1} carry these results
over to the Newton maps of \(\cos z\), \(\sinh z\), \(\cosh z\), and
\(a_1e^{\lambda z}+a_2e^{-\lambda z}\), where
\(a_1,a_2,\lambda\in\mathbb C\setminus\{0\}\). We state the corresponding results in Remark~\ref{rem:other}.

\section{Main results}\label{sec:main}

\subsection{Setting}\label{subsec:setting}

Throughout the paper, we write \(f=\Nsin\), so that
\(f(z)=z-\tan z\). Unless otherwise specified, all closures and
boundaries are taken in the Riemann sphere \(\Ch\).

For each \(k\in\Z\), let \(c_k=k\pi\), let \(\mathcal{U}_k\) be the
immediate basin of the superattracting fixed point \(c_k\), and let
\(p_k=\frac{\pi}{2}+k\pi\) be the pole immediately to its right. We set
\[
\begin{aligned}
	\ell_k &= \{c_k+it:t\in\R\},\\
	\chg{L_k} &= \{p_k+it:t\in\R\},\\
	S_k &= \bigl\{z\in\C:|\Re z-c_k|<\frac{\pi}{2}\bigr\}.
\end{aligned}
\]
By Lemma~\ref{lem:sin}, the domain \(\mathcal{U}_k\) is simply
connected, \(\mathcal{U}_k=\mathcal{U}_0+k\pi\), and
\[
\ell_k\subset\mathcal{U}_k\subset S_k,
\qquad \chg{L_k}\subset\mathcal{J}(f).
\]
In the finite plane, the strip \(S_k\) is bounded by the vertical lines
\(\chg{L_{k-1}}\) and \(\chg{L_k}\).

For \(t\in\R\setminus\{0\}\), the periodicity of the tangent gives
\[
\tan(p_k+it)=-\cot(it)=i\coth t.
\]
Hence the action of \(f\) on \(\chg{L_k}\setminus\{p_k\}\) is given by
\begin{equation}\label{eq:h}
	f(p_k+it)=p_k+ih(t),
	\qquad h(t)=t-\coth t,
	\qquad t\in\R\setminus\{0\}.
\end{equation}
We let \(x^*=1.16556\ldots\) denote the unique solution of
\(\tan x=2x\) in \((0,\pi/2)\) (see Lemma~\ref{lem:disc}).
We write \(t_1=1.19967\ldots\) for the unique positive zero of \(h\),
or equivalently, the unique positive solution of \(t\tanh t=1\).
For \(a\in\C\) and \(r>0\), we denote the open disc with centre \(a\)
and radius \(r\) by
\[
D(a,r)=\{z\in\C:|z-a|<r\}.
\]

Let \(\Omega\subset\C\) be a simply connected domain and fix
\(z_0\in\Omega\). A point \(v\in\partial\Omega\) is
\emph{accessible} from \(\Omega\) if there is a continuous curve
\(\gamma\colon[0,1]\to\Ch\) such that
\[
\gamma(0)=z_0,\qquad
\gamma(1)=v,\qquad
\gamma([0,1))\subset\Omega.
\]
An \emph{access} from \(\Omega\) to \(v\) is a homotopy class of such
curves, where the homotopy fixes both endpoints and every intermediate
curve stays in \(\Omega\) up to its terminal point \(v\).
We follow \cite[Section~2]{BFJK17} for this terminology.

\subsection{Common boundaries and the largest disc}\label{subsec:boundaries}

\begin{theorem}\label{thm:common}
	For every \(k\in\Z\), both \(\chg{L_{k-1}}\) and \(\chg{L_k}\) are contained in
	\(\partial\mathcal{U}_k\). Consequently,
	\[
	\overline{\mathcal{U}_k}\cap\overline{\mathcal{U}_{k+1}}
	=\partial\mathcal{U}_k\cap\partial\mathcal{U}_{k+1}
	=\chg{L_k}\cup\{\infty\}.
	\]
	If \(j,k\in\Z\) satisfy \(|j-k|\geq 2\), then
	\[
	\overline{\mathcal{U}_j}\cap\overline{\mathcal{U}_k}
	=\{\infty\}.
	\]
\end{theorem}

\begin{figure}[htbp]
\centering
\includegraphics[width=0.60\textwidth]{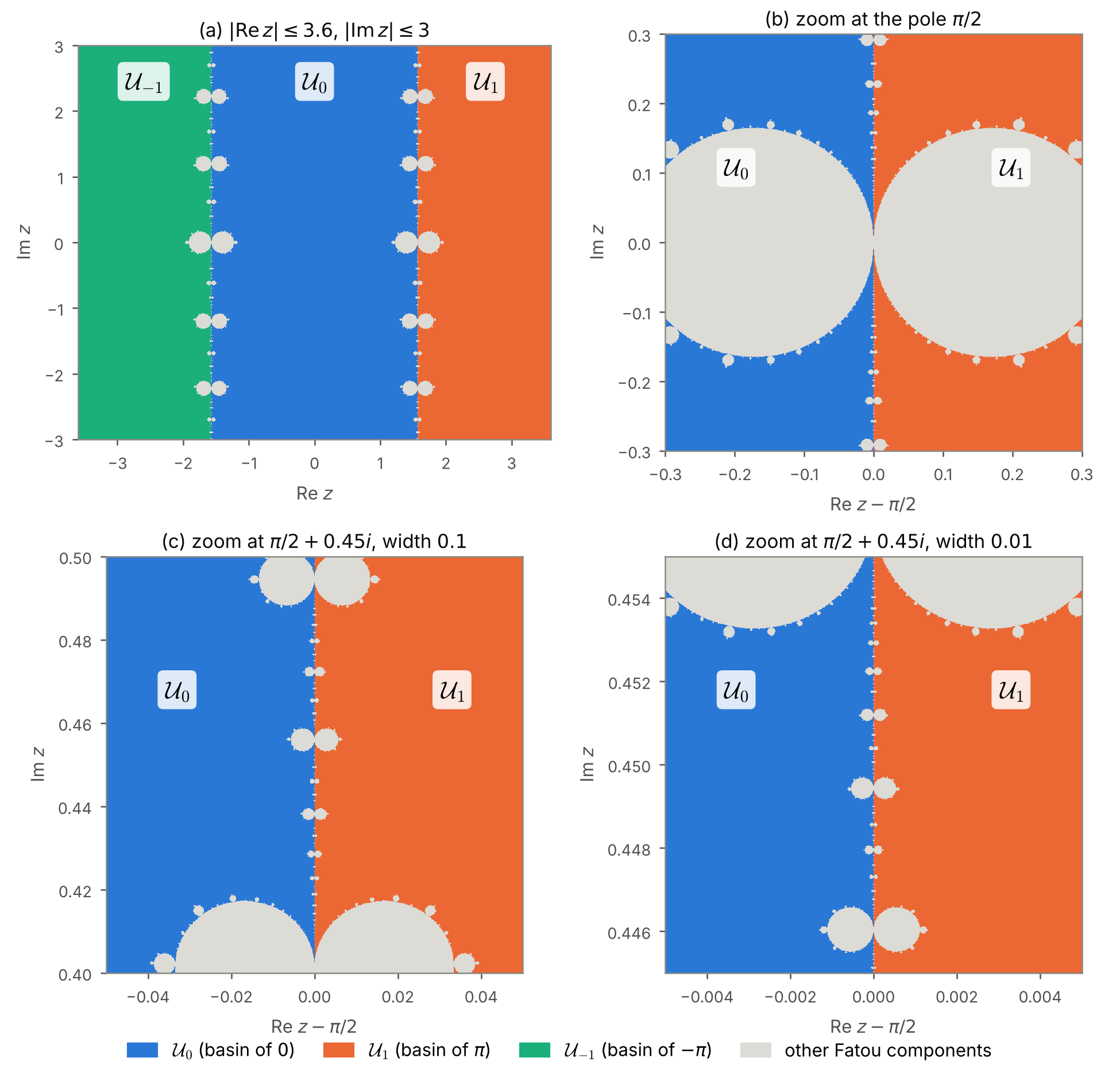}
\caption{The immediate basins $\chg{\mathcal{U}_{-1}}$, $\chg{\mathcal{U}_0}$ and $\chg{\mathcal{U}_1}$ of $f=\Nsin$, decided
exactly by the test of Remark~\ref{rem:membership}, and the other Fatou
components (grey). At every scale, $\chg{\mathcal{U}_0}$ and $\chg{\mathcal{U}_1}$ meet along the whole line
$\Re z=\pi/2$ (Theorem~\ref{thm:common}).\chgnote{The labels inside the picture were changed from $U_k$ to $\mathcal{U}_k$.}}
\label{fig:common}
\end{figure}

\begin{remark}\label{rem:common}
	\textup{(i)} The proof of Theorem~\ref{thm:common} \chg{rests on two main ingredients}.
	First, \(f\) is univalent on the quarter-strip
	\[
	\{z\in\C:0<\Re z<\pi/2,\ \Im z>0\}
	\]
	by Lemma~\ref{lem:quarter}. Second, the prepoles on \(\chg{L_0}\), that is,
	the points whose forward orbits reach \(\pi/2\) after finitely many
	iterations, are dense in \(\chg{L_0}\) by Lemma~\ref{lem:h}. This density
	is also implicit in the proof of \cite[Example~7.2]{BFJK17}.
	
	\medskip
	\noindent
	\textup{(ii)} By Lemma~\ref{lem:lc}, the boundaries of
	\(\mathcal{U}_k\) and \(\mathcal{U}_{k+1}\) are locally connected.
	Together with Theorem~\ref{thm:common} and
	Lemma~\ref{lem:bottcher}\textup{(c)}, this shows that every point
	of \(\chg{L_k}\) is accessible from both basins. The remaining Fatou
	components near \(\chg{L_0}\) are iterated preimages of immediate basins
	\(\mathcal{U}_{\chg{m}}\) \cite[Lemma~8.5]{BFJK25}.
	In the numerical plot in Figure~\ref{fig:common}, these components
	appear as pairs of disc-like regions whose boundaries meet \(\chg{L_0}\)
	at prepoles. By Theorem~\ref{thm:model}\textup{(c)}, the prepoles
	on \(\chg{L_0}\) are precisely the points of \(\chg{L_0}\) with two accesses
	from \(\mathcal{U}_0\).
\end{remark}

\begin{samepage}
\begin{proposition}\label{prop:disc}
For every $k\in\Z$ and every $z\in\C$ with $0<|z-k\pi|<x^*$,
\[
|f(z)-k\pi|\le\tan|z-k\pi|-|z-k\pi|<|z-k\pi| .
\]
Consequently, $D(k\pi,x^*)\subset \mathcal{U}_k$, and this is the largest disc centred at
$k\pi$ contained in $\mathcal{U}_k$, because $k\pi\pm x^*\in\partial \mathcal{U}_k$. Moreover,
$\mathcal{U}_k\cap\R=(k\pi-x^*,k\pi+x^*)$.
\end{proposition}
\end{samepage}

\begin{figure}[htbp]
\centering
\includegraphics[width=\textwidth]{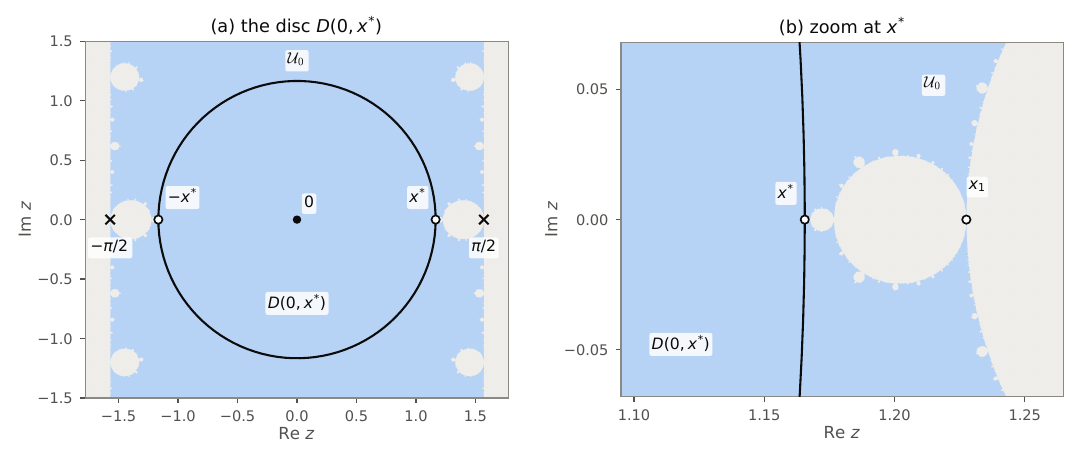}
\chgcaption
\caption{The largest disc (Proposition~\ref{prop:disc}). (a) The disc
$D(0,x^*)$ in $\mathcal{U}_0$ (blue). The complement of $\mathcal{U}_0$ is
grey, and the crosses mark the poles $\pm\pi/2$. (b) Zoom at $x^*$. The circle
$|z|=x^*$ touches $\partial\mathcal{U}_0$ at the point $x^*$ of the cycle of
period two. The point $x_1$ is the common landing point of $R(\frac29)$ and
$R(\frac5{18})$ (see Remark~\ref{rem:model}(ii)).}
\label{fig:largest-disc}
\end{figure}

\begin{remark}\label{rem:disc}
	Cloutier \emph{et al.} \cite{CDBSW24} have studied the real dynamics of	\(\Nsin\) and showed that
	\[
	\mathcal{U}_0\cap\R=(-x^*,x^*).
	\]
	They also gave numerical evidence for the inclusion
	\(D(0,x^*)\subset\mathcal{U}_0\), where \(x^*\approx 1.166\)
	\cite[Section~2.3.5]{CDBSW24}. Proposition~\ref{prop:disc} establishes
	this inclusion \chg{(see Figure~\ref{fig:largest-disc}). As noted in
	\cite{CDBSW24}, no larger disc centred at \(0\) lies in \(\mathcal{U}_0\): since}
	\(x^*\) and \(-x^*\) form a cycle of period two,
	both points lie outside \(\mathcal{U}_0\)\chg{, and every} disc centred at \(0\)
	with radius greater than \(x^*\) contains these points. It follows that
	\(D(0,x^*)\) is the largest open disc centred at \(0\) and contained
	in \(\mathcal{U}_0\).
	
	The proof of \cite[Proposition~8.6]{BFJK25} uses the inclusion
	\(D(k\pi,\varrho)\subset\mathcal{U}_k\) for some \(\varrho>0\)
	independent of \(k\). Proposition~\ref{prop:disc} gives the optimal
	choice \(\varrho=x^*\) for every \(k\in\Z\).
\end{remark}

\subsection{Internal rays and the dynamics on the common
boundary}\label{subsec:rays}

We describe the boundary of \(\mathcal{U}_0\) using the Böttcher
coordinate. By Lemma~\ref{lem:bottcher}, there is a unique conformal
map \(B\colon\mathcal{U}_0\to\D\) such that
\[
B(f(z))=B(z)^3 \quad (z\in\mathcal{U}_0),
\qquad B'(0)=\frac{i}{\sqrt{3}}.
\]
For \(\theta\in\T=\R/\Z\), we define the \emph{internal ray} of
angle \(\theta\) by
\[
R(\theta)=\bigl\{B^{-1}(re^{2\pi i\theta}):0<r<1\bigr\}.
\]
The functional equation for \(B\) yields \(f(R(\theta))=R(3\theta)\),
with angles taken modulo \(1\).

Since \(\partial\mathcal{U}_0\) is locally connected by
Lemma~\ref{lem:lc}, Lemma~\ref{lem:bottcher} gives a continuous
extension of \(B^{-1}\) to \(\overline{\D}\) in the spherical metric.
Consequently, each internal ray \(R(\theta)\) lands at the point
\[
\varphi(\theta)
=\lim_{r\uparrow 1}B^{-1}(re^{2\pi i\theta})
\in\partial\mathcal{U}_0,
\]
and the landing map \(\varphi\colon\T\to\partial\mathcal{U}_0\) is
continuous and surjective.

For the statement of the landing relation, we call an unordered
pair of angles a \emph{leaf} if it has one of the forms
\begin{equation}\label{eq:leaves}
	\begin{gathered}
		\left\{0,\frac12\right\},
		\qquad
		\left\{\frac{m}{2\cdot3^n},\frac{m+1}{2\cdot3^n}\right\},\\
		m,n\in\Z,\qquad n\geq 1,\qquad
		0\leq m<2\cdot3^n,\qquad m\equiv 1\pmod{3}.
	\end{gathered}
\end{equation}
The second form gives the two leaves
\[
\left\{\frac16,\frac13\right\},
\qquad
\left\{\frac23,\frac56\right\}
\]
when \(n=1\), and the six leaves
\[
\begin{gathered}
	\left\{\frac1{18},\frac19\right\},\quad
	\left\{\frac29,\frac5{18}\right\},\quad
	\left\{\frac7{18},\frac49\right\},\\
	\left\{\frac59,\frac{11}{18}\right\},\quad
	\left\{\frac{13}{18},\frac79\right\},\quad
	\left\{\frac89,\frac{17}{18}\right\}
\end{gathered}
\]
when \(n=2\). In the proof of Theorem~\ref{thm:model}, we show that
each angle belongs to at most one leaf.

\begin{theorem}\label{thm:model}
	Let \(f=\Nsin\), and let \(B\), \(R(\theta)\), and \(\varphi\)
	be as defined above. Then the following assertions hold.
	\begin{enumerate}
		\item[\emph{(a).}] The internal rays along the coordinate axes are given by
		\[
		\begin{aligned}
			R(0)&=\{-iy:y>0\},&
			R\left(\tfrac12\right)&=\{iy:y>0\},\\
			R\left(\tfrac14\right)&=(0,x^*),&
			R\left(\tfrac34\right)&=(-x^*,0).
		\end{aligned}
		\]
		In particular,
		\[
		\varphi(0)=\varphi\left(\tfrac12\right)=\infty,\;
		\varphi\left(\tfrac14\right)=x^*,\;
		\varphi\left(\tfrac34\right)=-x^*.
		\]
		
		\item[\emph{(b).}] The \chg{fibres} of \(\varphi\) over \(\infty\) and the two poles
		adjacent to \(\chg{\mathcal{U}_0}\) are
		\[
		\begin{aligned}
			\varphi^{-1}(\{\infty\})
			&=\left\{0,\frac12\right\},\\
			\varphi^{-1}\left(\left\{\frac{\pi}{2}\right\}\right)
			&=\left\{\frac16,\frac13\right\},\\
			\varphi^{-1}\left(\left\{-\frac{\pi}{2}\right\}\right)
			&=\left\{\frac23,\frac56\right\}.
		\end{aligned}
		\]
		
		\item[\emph{(c).}] For distinct \(\theta,\theta'\in\T\), we have
		\(\varphi(\theta)=\varphi(\theta')\) if and only if
		\(\{\theta,\theta'\}\) is a leaf in \eqref{eq:leaves}.
		Consequently, \(\varphi\) induces a homeomorphism from the quotient
		of \(\T\) obtained by identifying the two angles of each leaf
		onto \(\partial\chg{\mathcal{U}_0}\).
		
		Every point of \(\partial\chg{\mathcal{U}_0}\) has either one or two accesses
		from \(\chg{\mathcal{U}_0}\). A point \(v\in\partial\chg{\mathcal{U}_0}\) has two accesses
		precisely when \(v=\infty\) or
		\[
		f^n(v)\in\left\{-\frac{\pi}{2},\frac{\pi}{2}\right\}
		\quad\text{for some integer }n\geq 0.
		\]
		
		\item[\emph{(d).}] Let \(C\subset[0,1]\) denote the middle-thirds Cantor set.
		Then
		\[
		\varphi^{-1}\bigl(\chg{L_0}\cup\{\infty\}\bigr)
		=\frac12 C,
		\]
		where we regard \(\frac12 C\subset[0,\frac12]\) as a subset of
		\(\T\). The restriction of \(\varphi\) to \(\frac12 C\) maps
		onto \(\chg{L_0}\cup\{\infty\}\). Two distinct angles in \(\tfrac12 C\)
		have the same image precisely when they are \(0\) and \(\tfrac12\),
		or when they are the two endpoints of the same connected
		component of \([0,\frac12]\setminus\frac12 C\).
	\end{enumerate}
\end{theorem}

\begin{figure}[htbp]
\centering
\includegraphics[width=0.75\textwidth]{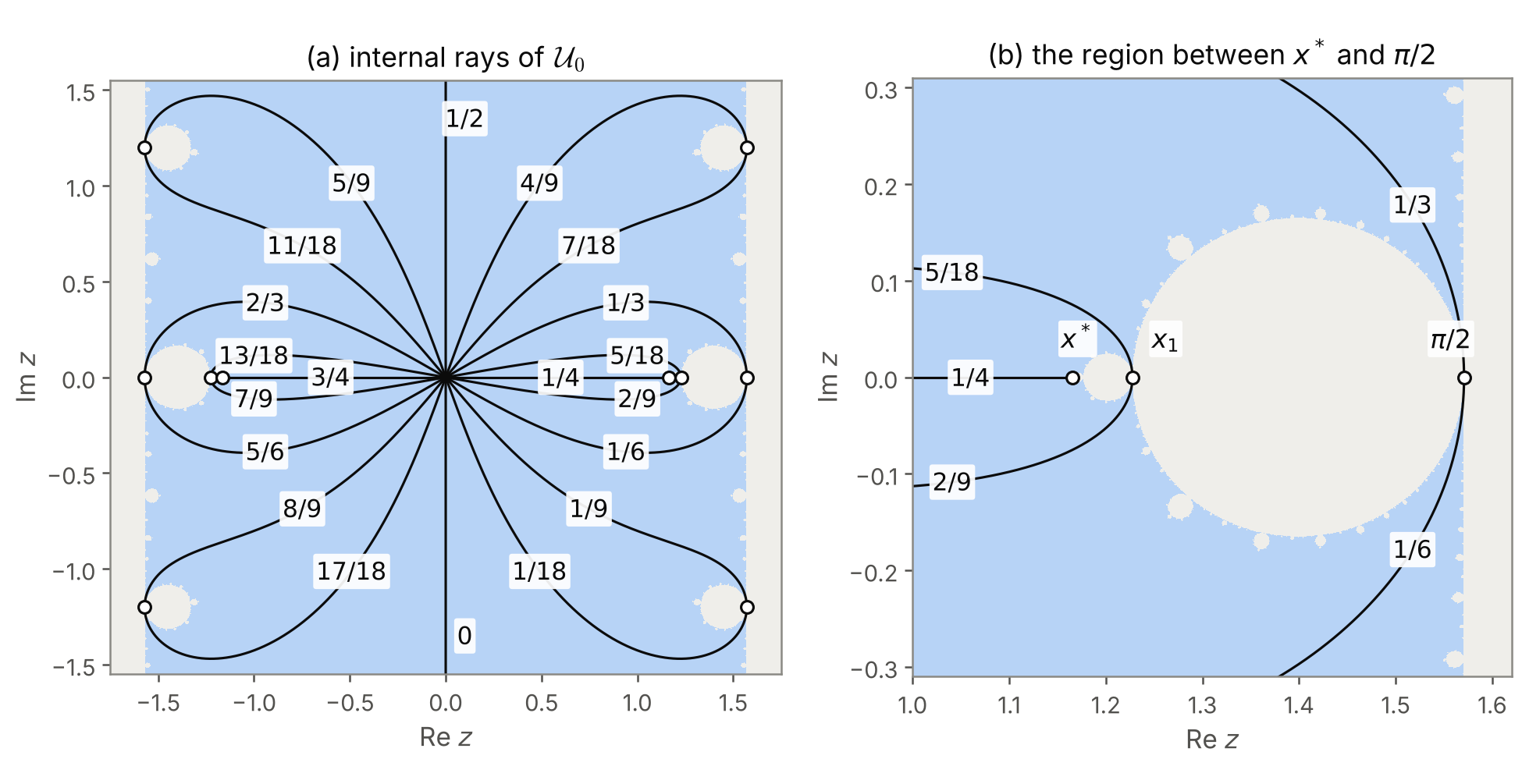}
\caption{Internal rays of $\chg{\mathcal{U}_0}$ (Theorem~\ref{thm:model}). (a) The rays
$R(\frac{k}{18})$, $0\le k\le17$, and $R(\frac14)$, $R(\frac34)$, labelled by
their angles; $\chg{\mathcal{U}_0}$ is blue and its complement grey. Apart from $R(0)$,
$R(\frac14)$, $R(\frac12)$ and $R(\frac34)$, the rays were computed with the
inverse branch $G$ of Lemma~\ref{lem:quarter} (for instance
$R(\frac7{18})=G(R(\frac16))$) and the symmetries of
Lemma~\ref{lem:bottcher}(b). White dots mark the common landing points of the
leaves (see Remark~\ref{rem:model}(ii)) and the landing points $\pm x^*$ of
$R(\frac14)$ and $R(\frac34)$. (b) The region between $x^*$ and the pole
$\frac{\pi}{2}$.\chgnote{In the title of panel (a), $U_0$ was changed to $\mathcal{U}_0$.}}
\label{fig:rays}
\end{figure}

\begin{remark}\label{rem:model}
	\textup{(i)} By Lemma~\ref{lem:bottcher}\textup{(b)}, the reflection
	\(\sigma(z)=-\overline{z}\) maps \(R(\theta)\) onto \(R(-\theta)\).
	Since \(\sigma(\chg{L_0})=\chg{L_{-1}}\) and \(1-C=C\), we deduce that
	\[
	\varphi^{-1}\bigl(\chg{L_{-1}}\cup\{\infty\}\bigr)
	=\frac12+\frac12 C
	\qquad\text{in }\T.
	\]
	For each \(k\in\Z\), the identity
	\(\mathcal{U}_k=\mathcal{U}_0+k\pi\) allows us to use
	\(z\mapsto B(z-k\pi)\) as the Böttcher coordinate on
	\(\mathcal{U}_k\). Thus translation by \(k\pi\) carries the boundary
	description in Theorem~\ref{thm:model} to \(\mathcal{U}_k\) and
	preserves the angles of the corresponding internal rays.
	
	\medskip
	\noindent
	\textup{(ii)} The leaves of level \(n\geq 2\) are obtained from the
	two level-one leaves by \(n-1\) successive pullbacks under
	\(\theta\mapsto 3\theta\), using the same inverse branch for both
	endpoints at each step. For example, the rays \(R(\tfrac7{18})\)
	and \(R(\tfrac49)\) land at the prepole \(\tfrac{\pi}{2}+it_1\).
	The rays \(R(\tfrac29)\) and \(R(\tfrac5{18})\) land at
	\(x_1=1.22758\ldots\), where \(x_1\in(x^*,\tfrac{\pi}{2})\)
	satisfies \(f(x_1)=-\tfrac{\pi}{2}\)
	(see Figure~\ref{fig:rays}). In particular, the real boundary point
	\(x_1\in\partial\mathcal{U}_0\) lies strictly to the right of
	\(\mathcal{U}_0\cap\R=(-x^*,x^*)\).
\end{remark}

\begin{figure}[htbp]
\centering
\includegraphics[width=\textwidth]{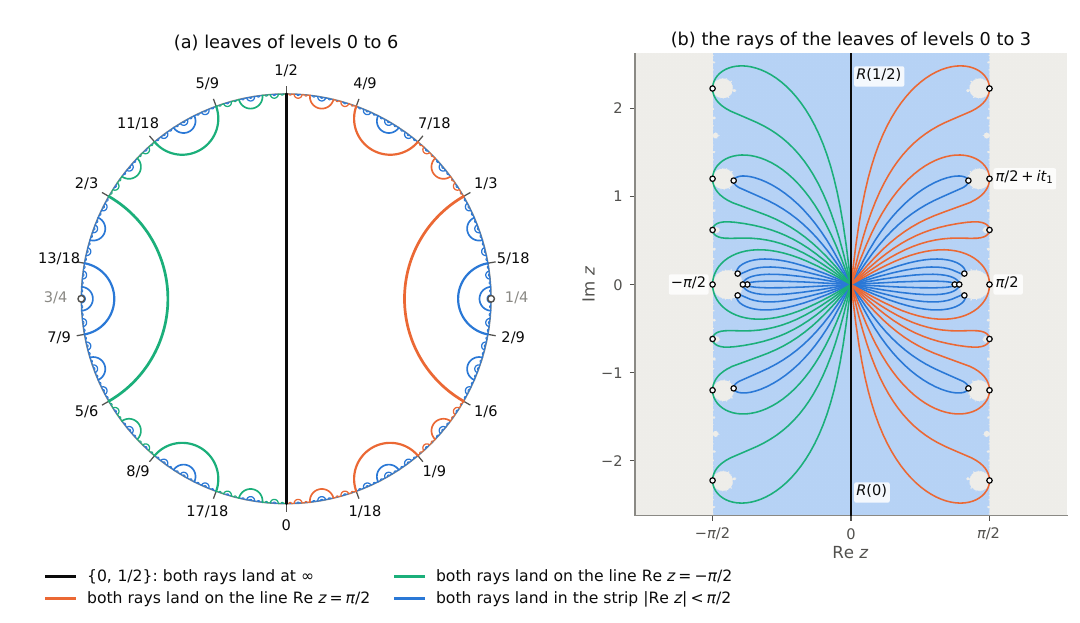}
\chgcaption
\caption{The landing relation of Theorem~\ref{thm:model}. (a) The leaves
\eqref{eq:leaves} of levels $0$ to $6$, drawn as hyperbolic geodesics of the
unit disc. The angle $\theta$ is placed at $-ie^{2\pi i\theta}$, so that the
picture is aligned with the $z$-plane. By Theorem~\ref{thm:model}(c),
$\partial\mathcal{U}_0$ is the circle with the two end points of each leaf
identified. The rays of the black leaf $\{0,\frac12\}$ land at $\infty$. A leaf
of positive level is orange if its angles lie in $\frac12C$ and green if they
lie in $\frac12+\frac12C$; by Theorem~\ref{thm:model}(d) and
Remark~\ref{rem:model}(i), these are the leaves whose rays land on the lines
$\Re z=\pi/2$ and $\Re z=-\pi/2$. The rays of the blue leaves land in the open
strip $|\Re z|<\pi/2$. (b) The $54$ rays $R(k/54)$, which are the rays of the
leaves of levels $0$ to $3$, in the same colours, computed as in
Figure~\ref{fig:rays}. White dots mark the common landing points.}
\label{fig:lamination}
\end{figure}

\begin{corollary}\label{cor:doubling}
	Let \(\kappa\colon[0,1]\to[0,1]\) be the Cantor function, and
	let \(\widehat f_0\) be the restriction of \(f\) to \(\chg{L_0}\), extended
	to \(\chg{L_0}\cup\{\infty\}\) by
	\(\widehat f_0(\pi/2)=\widehat f_0(\infty)=\infty\).
	There exists a homeomorphism
	\(H\colon\T\to \chg{L_0}\cup\{\infty\}\) satisfying
	\[
	H\bigl(\kappa(2\theta)\bigr)=\varphi(\theta)
	\quad\left(\theta\in\tfrac12 C\right),
	\qquad
	H(2x)=\widehat f_0(H(x))
	\quad(x\in\T),
	\]
	where \(\kappa(2\theta)\) is read modulo \(1\) in the argument of
	\(H\). Equivalently, the extension of \(t\mapsto t-\coth t\) to
	\(\R\cup\{\infty\}\) that sends \(0\) and \(\infty\) to \(\infty\)
	is topologically conjugate to the doubling map on \(\T\).
\end{corollary}

\begin{figure}[htbp]
\centering
\includegraphics[width=\textwidth]{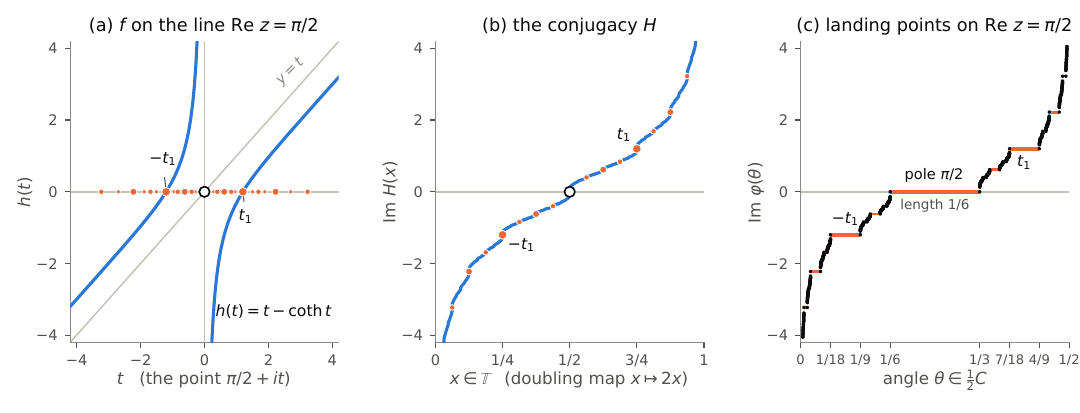}
\chgcaption
\caption{The dynamics on the common boundary. (a) The map $h(t)=t-\coth t$,
which describes $f$ on the line $\Re z=\pi/2$ by \eqref{eq:h}. The dots on the
axis are the prepoles of generations $0$ (the pole, white) to $4$, that is,
the solutions of $h^n(t)=0$ with $n\le 4$. The prepoles of all generations
together are dense by Lemma~\ref{lem:h}(b). (b) The conjugacy $H$ of
Corollary~\ref{cor:doubling}, shown as $x\mapsto\Im H(x)$. The dyadic
rationals in $(0,1)$ correspond to the prepoles; for instance
$H(\frac12)=\frac{\pi}{2}$, $H(\frac14)=\frac{\pi}{2}-it_1$ and
$H(\frac34)=\frac{\pi}{2}+it_1$. (c) The landing points of the rays with
angles in $\frac12C$ (Theorem~\ref{thm:model}(d)). The black points are
$(\theta,\Im\varphi(\theta))$ for the end points $\theta$ of the complementary
intervals of $\frac12C$ of the first nine stages. Each horizontal segment
joins the two end points of such an interval, which land at the same prepole.
By Corollary~\ref{cor:doubling}, $\varphi(\theta)=H(\kappa(2\theta))$ on
$\frac12C$.}
\label{fig:boundary-dynamics}
\end{figure}

\begin{remark}\label{rem:doubling}
	Lemma~\ref{lem:h} gives another proof of the existence of the
	conjugacy. Under the parametrization
	\(t\mapsto \frac{\pi}{2}+it\), the map \(\widehat f_0\) corresponds
	to the extension of \(h\) to \(\R\cup\{\infty\}\).
	By Lemma~\ref{lem:h}, this extension is an orientation-preserving
	circle covering of degree two, and the union of the iterated
	preimages of its fixed point \(\infty\) is dense.
	
	Let \(q\) be the standard monotone semiconjugacy from this covering
	to the doubling map, normalized by \(q(\infty)=0\). For each
	\(n\geq 1\), \(q\) is injective on the \(n\)-th preimage set of
	\(\infty\). Indeed, if two distinct points of that set belonged to
	one \chg{fibre}, they would admit lifts \(u<v\) in an interval on which
	a nondecreasing lift \(Q\) of \(q\) is constant. For a strictly
	increasing lift \(F\) of the covering, \(F^n(u)\) and \(F^n(v)\)
	differ by a positive integer. Since \(Q\) has degree one, the
	values \(Q(F^n(u))\) and \(Q(F^n(v))\) differ by the same integer.
	This contradicts the lifted semiconjugacy identity, which gives
	\[
	Q(F^n(v))-Q(F^n(u))=2^n\bigl(Q(v)-Q(u)\bigr)=0.
	\]
	Every \chg{fibre} of \(q\) is a point or a closed arc. By density, a
	nondegenerate \chg{fibre} would contain two distinct iterated preimages
	of \(\infty\). Since \(\infty\) is fixed, both points would belong
	to the same \(n\)-th preimage set for some \(n\), contradicting
	injectivity on that set. Thus \(q\) is a homeomorphism.
	Corollary~\ref{cor:doubling} gives an explicit realization of the
	conjugacy in terms of \(\varphi\) and \(\kappa\)
	\chg{(see Figure~\ref{fig:boundary-dynamics})}.
\end{remark}

For a domain \(U\), a point \(z\in U\), and a Borel set
\(E\subset\partial U\), we write \(\omega(z,E,U)\) for the
harmonic measure of \(E\) in \(U\) with pole at \(z\) \chg{(see \cite{GM05,Ran95})}.

\begin{corollary}\label{cor:harmonic}
	For \(k\in\Z\), let
	\(\omega_k=\omega(k\pi,\cdot,\mathcal{U}_k)\). Then the following
	statements hold.
	\begin{enumerate}
		\item[\textup{(a)}]
		The set
		\[
		\Theta=\{\theta\in\T:
		\varphi(\theta)\in \chg{L_{-1}}\cup \chg{L_0}\cup\{\infty\}\}
		\]
		satisfies
		\[
		\Theta=\tfrac12 C\cup\bigl(\tfrac12+\tfrac12 C\bigr)
		\qquad\text{in }\T.
		\]
		It is a Cantor set of Lebesgue measure zero, with Hausdorff
		dimension \(\log 2/\log 3\).
		
		\item[\textup{(b)}]
		We have \(\omega_k(\chg{L_{k-1}}\cup \chg{L_k}\cup\{\infty\})=0\).
		Consequently, \(\omega_k\) is carried by
		\(\partial\mathcal{U}_k\cap S_k\), and the common boundary
		\(\chg{L_k}\cup\{\infty\}\) has harmonic measure zero in both
		\(\mathcal{U}_k\) and \(\mathcal{U}_{k+1}\).
		
		\item[\textup{(c)}]
		For \(\omega_k\)-almost every \(v\in\partial\mathcal{U}_k\), there
		is exactly one access from \(\mathcal{U}_k\) to \(v\).
	\end{enumerate}
	The conclusions in \textup{(b)} and \textup{(c)} hold for harmonic
	measure with any pole in the corresponding basin, since
	harmonic-measure null sets are independent of the pole.
\end{corollary}

\begin{figure}[htbp]
\centering
\includegraphics[width=\textwidth]{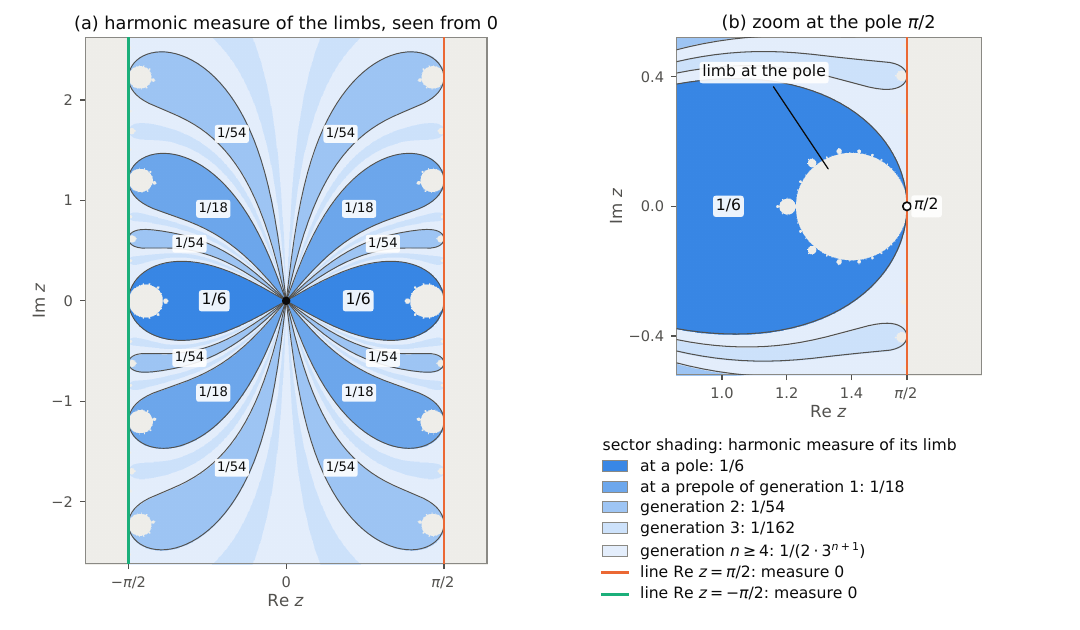}
\chgcaption
\caption{Harmonic measure seen from $0$ (Corollary~\ref{cor:harmonic}). Let
$v$ be a prepole of generation $n\ge0$ on one of the lines $\Re z=\pm\pi/2$,
that is, $f^n(v)=\pm\pi/2$ with $n$ minimal. The two rays landing at $v$ have
angles $a<b$ with $b-a=1/(2\cdot3^{n+1})$ (see the proof of
Theorem~\ref{thm:model}(c)), and they cut off the sector
$\bigcup_{a<\theta<b}R(\theta)$ of $\mathcal{U}_0$. We call $\varphi([a,b])$
the \emph{limb} at $v$. Since
$\omega_0(E)=\Leb(\varphi^{-1}(E))$ for Borel sets
$E\subset\partial\mathcal{U}_0$ (see the proof of
Corollary~\ref{cor:harmonic}(b)) and $\varphi$ is injective outside a
countable set (Theorem~\ref{thm:model}(c)), the limb at $v$ has harmonic
measure $b-a$. This is $1/6$ for each of the two poles, $1/18$ for each of
the four prepoles of generation $1$, and $1/54$ for each of the eight prepoles
of generation $2$. Over all prepoles these numbers add up to $1$, in
accordance with Corollary~\ref{cor:harmonic}(b). Each sector is shaded
according to the harmonic measure of its limb; darker shading means larger
harmonic measure. (a) The strip $|\Re z|\le\pi/2$; the thin curves are the
rays landing at the prepoles of generations $0$ to $2$. (b) Zoom at the pole
$\pi/2$. The sector of a point was found from the angle of its internal ray,
which was computed from the quadrants visited by the orbit of the point
(Lemma~\ref{lem:bottcher}(b)).}
\label{fig:limbs}
\end{figure}

\begin{remark}\label{rem:brownian}
	Let \((W_t)_{t\geq 0}\) be planar Brownian motion started at
	\(z\in\mathcal{U}_k\), and let
	\[
	\chg{\eta_k}=\inf\{t\geq 0:W_t\notin\mathcal{U}_k\}
	\]
	be its first exit time from \(\mathcal{U}_k\).
	Since \(\mathcal{U}_k\subset S_k\), the time \(\chg{\eta_k}\) is bounded
	above by the first exit time of \(\Re W_t\) from
	\((k\pi-\pi/2,k\pi+\pi/2)\). The latter is almost surely finite.
	By Kakutani's theorem (see \cite{GM05,MP10}), for every Borel set
	\(E\subset\partial\mathcal{U}_k\cap\C\), we have
	\[
	\omega(z,E,\mathcal{U}_k)
	=\mathbb{P}_z\bigl(W_{\chg{\eta_k}}\in E\bigr).
	\]
	Corollary~\ref{cor:harmonic}\textup{(b)} therefore yields
	\[
	\mathbb{P}_z\bigl(
	W_{\chg{\eta_k}}\in\partial\mathcal{U}_k\cap S_k
	\bigr)=1.
	\]
	In particular, Brownian motion started in \(\mathcal{U}_k\) exits
	through either of the two common boundary lines \(\chg{L_{k-1}}\) and
	\(\chg{L_k}\) with probability zero \chg{(see Figure~\ref{fig:limbs})}.
\end{remark}

\begin{remark}\label{rem:other}
	Consider
	\[
	g(z)=a_1e^{\lambda z}+a_2e^{-\lambda z},
	\qquad a_1,a_2,\lambda\in\C\setminus\{0\}.
	\]
	This family includes \(\cos z\), \(\sinh z\), and \(\cosh z\).
	By \cite[Theorem~2.2]{AC1}, there exists an affine map
	\(T(z)=-i\lambda z+\beta\) such that
	\[
	N_g=T^{-1}\circ\Nsin\circ T.
	\]
	The immediate basin of the zero \(\zeta_k=T^{-1}(k\pi)\) is
	\(V_k=T^{-1}(\mathcal{U}_k)\).
	
	The map \(T^{-1}\) extends to a homeomorphism of \(\Ch\) fixing
	\(\infty\). Theorem~\ref{thm:common} therefore gives
	\[
	\overline{V_k}\cap\overline{V_{k+1}}
	=\partial V_k\cap\partial V_{k+1}
	=T^{-1}(\chg{L_k})\cup\{\infty\}.
	\]
	Since \(T^{-1}\) is a similarity of ratio \(1/|\lambda|\),
	Proposition~\ref{prop:disc} shows that the largest open disc
	centred at \(\zeta_k\) and contained in \(V_k\) has radius
	\(x^*/|\lambda|\).
	
	We use \(B_k^g(z)=B(T(z)-k\pi)\) as the Böttcher coordinate on
	\(V_k\). With this choice, Theorem~\ref{thm:model} gives the same
	landing relation, and the landing map is
	\[
	\theta\longmapsto T^{-1}\bigl(\varphi(\theta)+k\pi\bigr),
	\]
	with \(\infty+k\pi=\infty\). Translation by \(k\pi\), followed by
	\(T^{-1}\), carries the conjugacy in Corollary~\ref{cor:doubling}
	to \(T^{-1}(\chg{L_k})\cup\{\infty\}\). Likewise, conformal invariance of
	harmonic measure and preservation of accesses under \(T^{-1}\)
	give the analogues of Corollary~\ref{cor:harmonic} for the basins
	\(V_k\).
\end{remark}

\section{Auxiliary lemmas}\label{sec:lemmas}

We use the notation of Section~\ref{subsec:setting} and write
\(\tau(z)=\overline z\) and \(\sigma(z)=-\overline z\).
We denote by \(\Sing(f)\) the closure in \(\C\) of the set of
finite critical and finite asymptotic values of \(f\).
\chg{The following facts are proved in \cite[Example~7.2]{BFJK17} and
\cite[Proposition~4.1]{BFJK20} and are collected in
\cite[Lemma~8.2]{BFJK25}; see also \cite[Lemma~3.5]{AC1}.}

\begin{lemma}\label{lem:sin}
	Let \(f=\Nsin\). The following assertions hold.
	\begin{enumerate}
		\item[\textup{(a).}]
		The map \(f\) satisfies \(f(z+\pi)=f(z)+\pi\). For every \(k\in\Z\),
		the immediate basin \(\mathcal{U}_k\) of \(c_k=k\pi\) is simply
		connected, and
		\[
		\mathcal{U}_k=\mathcal{U}_0+k\pi,
		\qquad
		\deg_{c_k}f=\deg(f|_{\mathcal{U}_k})=3.
		\]
		The line \(\ell_k\) is forward invariant and lies in
		\(\mathcal{U}_k\). The points \(c_k\), \(k\in\Z\), are the only
		critical points of \(f\), and \(f\) has no finite asymptotic values.
		Consequently,
		\[
		\Sing(f)=\{c_k:k\in\Z\}.
		\]
		
		\item[\textup{(b).}]
		For every \(k\in\Z\), the pole \(p_k\) is simple and
		\(\chg{L_k}\subset\mathcal{J}(f)\). In particular,
		\(\mathcal{U}_k\subset S_k\).
		
		\item[\textup{(c).}]
		Uniformly in \(\Re z\), we have
		\[
		f(z)=
		\begin{cases}
			z-i+O(e^{-2\Im z}), & \Im z\to+\infty,\\
			z+i+O(e^{2\Im z}), & \Im z\to-\infty.
		\end{cases}
		\]
		
		\item[\textup{(d).}]
		For every Fatou component \(V\), there exist \(k\in\Z\) and
		\(n\geq0\) such that \(f^n(V)\mathrel{\chg{\subset}}\mathcal{U}_k\).
		In particular, \(f\) has no wandering domains.
	\end{enumerate}
\end{lemma}

\begin{lemma}[{\chg{\cite[Proposition~8.3]{BFJK25}}}]\label{lem:lc}
	For every \(k\in\Z\), the spherical boundary
	\(\partial\mathcal{U}_k\) is locally connected.
\end{lemma}

See also \chg{\cite[Theorem~2.3]{AC1}, and} \cite[Theorem~C]{BFJK25} for the
local connectivity of \(\mathcal{J}(f)\).

\begin{lemma}\label{lem:sym}
	The map \(f\) satisfies
	\[
	f(-z)=-f(z),\qquad
	f\circ\tau=\tau\circ f,\qquad
	f\circ\sigma=\sigma\circ f,\qquad
	f(z+\pi)=f(z)+\pi.
	\]
	Consequently,
	\[
	-\mathcal{U}_0=\tau(\mathcal{U}_0)=\sigma(\mathcal{U}_0)
	=\mathcal{U}_0,
	\qquad
	\mathcal{U}_k=\mathcal{U}_0+k\pi \quad (k\in\Z).
	\]
	Moreover, \(\tau(\chg{L_0})=\chg{L_0}\) and \(-\chg{L_0}=\sigma(\chg{L_0})=\chg{L_{-1}}\).
\end{lemma}

\begin{proof}
	The identities for \(f\) follow from the oddness and
	\(\pi\)-periodicity of \(\tan z\) and the identity
	\(\tan(\overline z)=\overline{\tan z}\).
	
	Let \(A\) be any of the maps \(z\mapsto-z\), \(\tau\), and \(\sigma\).
	If \(f^n(z)\to0\), then \(f^n(A(z))=A(f^n(z))\to0\).
	Applying the same argument to \(A^{-1}\), we see that \(A\) maps the
	basin of \(0\) onto itself. Since \(A\) fixes \(0\), it maps
	\(\mathcal{U}_0\) onto itself. Similarly, translation by \(k\pi\)
	commutes with \(f\) and maps the basin of \(0\) onto the basin
	of \(c_k\). It therefore carries \(\mathcal{U}_0\) onto
	\(\mathcal{U}_k\). The assertions concerning \(\chg{L_0}\) follow from
	the definitions of \(\tau\), \(\sigma\), and \(\chg{L_k}\).
\end{proof}

\begin{lemma}\label{lem:disc}
	The following assertions hold.
	\begin{enumerate}
		\item[\textup{(a).}]
		For every \(z\in D(0,\pi/2)\),
		\[
		|f(z)|\leq \tan|z|-|z|.
		\]
		
		\item[\textup{(b).}]
		The equation \(\tan x=2x\) has a unique solution \(x^*\) in
		\((0,\pi/2)\). Moreover,
		\[
		\frac{\pi}{4}<x^*<\frac{\pi}{2},
		\qquad
		\tan x<2x, \quad 0<x<x^*.
		\]
		
		\item[\textup{(c).}]
		If \(0<|z|<x^*\), then \(|f(z)|<|z|\).
		For every \(z\in D(0,x^*)\), we have \(f^n(z)\to0\).
		In particular, \(D(0,x^*)\subset\mathcal{U}_0\).
		
		\item[\textup{(d).}]
		The points \(x^*\) and \(-x^*\) form a repelling cycle of exact
		period two with multiplier \(\tan^4x^*=16(x^*)^4\).
		Both points belong to \(\mathcal{J}(f)\cap\partial\mathcal{U}_0\).
	\end{enumerate}
\end{lemma}

\begin{proof}
	\textbf{(a).}
	Write \(\tan z=\sum_{j=0}^{\infty}a_jz^j\) for \(|z|<\pi/2\).
	The identity \((\tan z)'=1+\tan^2z\) gives \(a_0=0\), \(a_1=1\),
	and
	\[
	(j+1)a_{j+1}=\sum_{\ell=0}^{j}a_\ell a_{j-\ell},
	\qquad j\geq1.
	\]
	Thus \(a_j\geq0\) for every \(j\geq0\), and
	\[
	|f(z)|\leq\sum_{j=2}^{\infty}a_j|z|^j
	=\tan|z|-|z|.
	\]
	
	\smallskip
	\noindent
	\textbf{(b).}
	Set \(\psi(x)=\tan x-2x\) on \([0,\pi/2)\).
	Since \(\psi'(x)=\sec^2x-2\), the function \(\psi\) decreases
	strictly on \((0,\pi/4)\) and increases strictly on
	\((\pi/4,\pi/2)\). Together with \(\psi(0)=0\) and
	\(\psi(x)\to+\infty\) as \(x\uparrow\pi/2\), this gives the
	assertion.
	
	\smallskip
	\noindent
	\textbf{(c).}
	Let \(\rho(r)=\tan r-r\) for \(0\leq r<\pi/2\).
	Since \(\rho'(r)=\tan^2r\), the function \(\rho\) is nondecreasing.
	By \textup{(a)} and \textup{(b)},
	\[
	|f(z)|\leq\rho(|z|)<|z|,\qquad 0<|z|<x^*.
	\]
	Hence \(D(0,x^*)\) is forward invariant, and induction gives
	\[
	|f^n(z)|\leq \rho^n(|z|),
	\qquad z\in D(0,x^*),\ n\geq0,
	\]
	where \(\rho^n\) denotes the \(n\)-fold iterate of \(\rho\).
	For \(0<r<x^*\), the decreasing sequence \((\rho^n(r))\)
	converges to a fixed point of \(\rho\) in \([0,r]\).
	Since \(\rho(t)<t\) for \(0<t<x^*\), the limit is \(0\).
	Thus \(D(0,x^*)\) lies in the basin of \(0\). The disc is
	connected and contains \(0\), so it lies in \(\mathcal{U}_0\).
	
	\smallskip
	\noindent
	\textbf{(d).}
	The defining equation for \(x^*\) gives \(f(x^*)=-x^*\), and
	oddness gives \(f(-x^*)=x^*\). Since \(f'(z)=-\tan^2z\),
	\[
	(f^2)'(x^*)=\tan^4x^*=16(x^*)^4>1,
	\]
	where the inequality follows from \(x^*>\pi/4\).
	The cycle is therefore repelling and lies in \(\mathcal{J}(f)\).
	By \textup{(c)}, both points belong to
	\(\overline{\mathcal{U}_0}\), and hence to
	\(\partial\mathcal{U}_0\).
\end{proof}

\begin{lemma}\label{lem:axes}
	We have
	\[
	i\R\subset\mathcal{U}_0,
	\qquad
	\mathcal{U}_0\cap\R=(-x^*,x^*).
	\]
	Moreover, \(\mathcal{U}_0\setminus i\R\) has exactly two connected
	components, namely
	\[
	\mathcal{U}_0^+=\mathcal{U}_0\cap\{z\in\C:\Re z>0\},
	\qquad
	\mathcal{U}_0^-=\mathcal{U}_0\cap\{z\in\C:\Re z<0\}.
	\]
\end{lemma}

\begin{proof}
	The inclusion \(i\R=\ell_0\subset\mathcal{U}_0\) follows from
	Lemma~\ref{lem:sin}\textup{(a)}. Choose a Riemann map
	\(\chi\colon\D\to\mathcal{U}_0\) with \(\chi(0)=0\).
	By Lemma~\ref{lem:sym}, the map
	\(\chi^{-1}\circ\sigma\circ\chi\) is an anticonformal
	automorphism of \(\D\) fixing \(0\). It therefore has the form
	\(w\mapsto e^{i\alpha}\overline w\) for some \(\alpha\in\R\).
	Its fixed-point set is the diameter
	\(\Delta=e^{i\alpha/2}(-1,1)\), which \(\chi\) maps onto
	\(\mathcal{U}_0\cap i\R=i\R\).
	
	The two half-discs of \(\D\setminus\Delta\) are interchanged by
	\(\chi^{-1}\circ\sigma\circ\chi\). Their images under \(\chi\)
	are therefore the two components of \(\mathcal{U}_0\setminus i\R\).
	The real part has constant sign on each component, and \(\sigma\)
	reverses that sign. This identifies the two components as
	\(\mathcal{U}_0^+\) and \(\mathcal{U}_0^-\).
	
	Similarly, the fixed-point set of
	\(\chi^{-1}\circ\tau\circ\chi\) is a diameter whose image is
	\(\mathcal{U}_0\cap\R\). Thus \(\mathcal{U}_0\cap\R\) is an
	open interval. By Lemma~\ref{lem:disc}, it contains \((-x^*,x^*)\)
	and both endpoints belong to \(\mathcal{J}(f)\). It follows that
	\(\mathcal{U}_0\cap\R=(-x^*,x^*)\).
\end{proof}

\chgnote{Lemmas~\ref{lem:h} and~\ref{lem:quarter} have been exchanged, so that no lemma is used
before it is proved. Their text is unchanged, except where it is marked.}

\begin{lemma}\label{lem:h}
	Let \(h(t)=t-\coth t\) for \(t\in\R\setminus\{0\}\).
	\begin{enumerate}
		\item[\textup{(a).}]
		The function \(h\) is odd and satisfies
		\[
		h'(t)=1+\frac{1}{\sinh^2t}>1\quad(t\neq0),
		\qquad
		h(t)<t-1\quad(t>0).
		\]
		Its restrictions to \((0,\infty)\) and \((-\infty,0)\) are
		increasing homeomorphisms onto \(\R\). We denote their inverses
		by \(h_+^{-1}\) and \(h_-^{-1}\), respectively. The unique
		positive zero of \(h\) is \(t_1\).
		
		\item[\textup{(b).}]
		Let
		\[
		\Pi=\{t\in\R:h^n(t)=0\text{ for some }n\geq0\},
		\]
		where \(h^0\) is the identity and all iterates up to time \(n\)
		are required to be defined. Under the parametrization
		\(t\mapsto\pi/2+it\) of \(\chg{L_0}\), the set \(\Pi\) corresponds to
		the points whose orbits reach the pole \(\pi/2\).
		It is the smallest subset of \(\R\) containing \(0\) and closed
		under application of both inverse branches. Moreover, \(\Pi\)
		is dense in \(\R\).
	\end{enumerate}
\end{lemma}

\begin{proof}
	\textbf{(a).}
	Oddness follows from that of \(\coth\). Differentiation gives
	the formula for \(h'\), and \(\coth t>1\) for \(t>0\) gives
	\(h(t)<t-1\). Since \(h(t)\to-\infty\) as \(t\downarrow0\)
	and \(h(t)\to+\infty\) as \(t\to+\infty\), the positive branch
	is an increasing homeomorphism onto \(\R\) and has a unique
	zero. Oddness gives the assertion for the negative branch.
	
	\smallskip
	\noindent
	\textbf{(b).}
	The correspondence with the points of \(\chg{L_0}\) follows from
	\eqref{eq:h}. If \(s\in\Pi\), then \(h_\pm^{-1}(s)\in\Pi\).
	Conversely, a point reaching \(0\) in \(n\) steps is obtained
	from \(0\) by \(n\) successive applications of the inverse
	branches. This proves minimality.
	
	Suppose that some open interval is disjoint from \(\Pi\).
	Choose a bounded open interval \(I\) whose closure is contained
	in that interval, and set \(I_n=h^n(I)\). For each \(n\geq0\),
	the map \(h^n\) is defined, continuous, and strictly increasing
	on \(\overline I\). In particular, \(I_n\) is a bounded interval
	whose closure avoids \(\Pi\), and
	\[
	|I_{n+1}|=\int_{I_n} h'(t)\,dt>|I_n|.
	\]
	We claim that \(I_n\) lies in \((-t_1,0)\) or \((0,t_1)\) for
	infinitely many \(n\). Indeed, if \(I_n\subset(t_1,\infty)\),
	then \(I_{n+1}\subset(0,\infty)\) and
	\[
	\inf I_{n+1}=h(\inf I_n)<\inf I_n-1.
	\]
	Thus the intervals cannot remain in \((t_1,\infty)\)
	indefinitely. Since their closures avoid both \(0\) and \(t_1\),
	the first interval to leave \((t_1,\infty)\) is contained in
	\((0,t_1)\). Oddness gives the corresponding conclusion when
	\(I_n\subset(-\infty,-t_1)\). Applying this argument from any
	starting index proves the claim.
	
	At every such index, \(|I_n|<t_1\) and
	\[
	|I_{n+1}|
	\geq\left(1+\frac{1}{\sinh^2t_1}\right)|I_n|.
	\]
	Since the lengths increase at every step, these infinitely
	many increases by a fixed factor greater than \(1\) force
	\(|I_n|\to\infty\). This contradicts \(|I_n|<t_1\) at
	infinitely many indices. Hence \(\Pi\) is dense.
\end{proof}

\begin{lemma}\label{lem:quarter}
	Let
	\[
	Q=\left\{z\in\C:0<\Re z<\frac{\pi}{2},\ \Im z>0\right\}
	\]
	and
	\[
	\Omega=\left\{w\in\C:\Re w<\frac{\pi}{2}\right\}
	\setminus\{w\in\C:\Re w\leq0,\ \Im w\geq0\}.
	\]
	In this lemma, closures are taken in \(\C\).
	\begin{enumerate}
		\item[\textup{(a).}]
		The map \(f\) sends \([0,\pi/2)\) bijectively onto
		\((-\infty,0]\), sends \(\{iy:y\geq0\}\) bijectively onto
		itself, and sends \(\{\pi/2+it:t>0\}\) bijectively onto \(\chg{L_0}\).
		On the last half-line,
		\[
		f\left(\frac{\pi}{2}+it\right)
		=\frac{\pi}{2}+ih(t),\qquad t>0.
		\]
		Moreover, \(f(z)\to\infty\) as \(z\to\pi/2\) and as
		\(|z|\to\infty\) within \(\overline Q\setminus\{\pi/2\}\).
		
		\item[\textup{(b).}]
		The restriction \(f\colon Q\to\Omega\) is conformal and onto.
		
		\item[\textup{(c).}]
		The restriction
		\(f\colon\overline Q\setminus\{\pi/2\}\to\overline\Omega\)
		is a homeomorphism.
		
		\item[\textup{(d).}]
		The corresponding assertions hold for \(\tau(Q)\) and
		\(\tau(\Omega)\).
	\end{enumerate}
\end{lemma}

\begin{figure}[htbp]
\centering
\includegraphics[width=\textwidth]{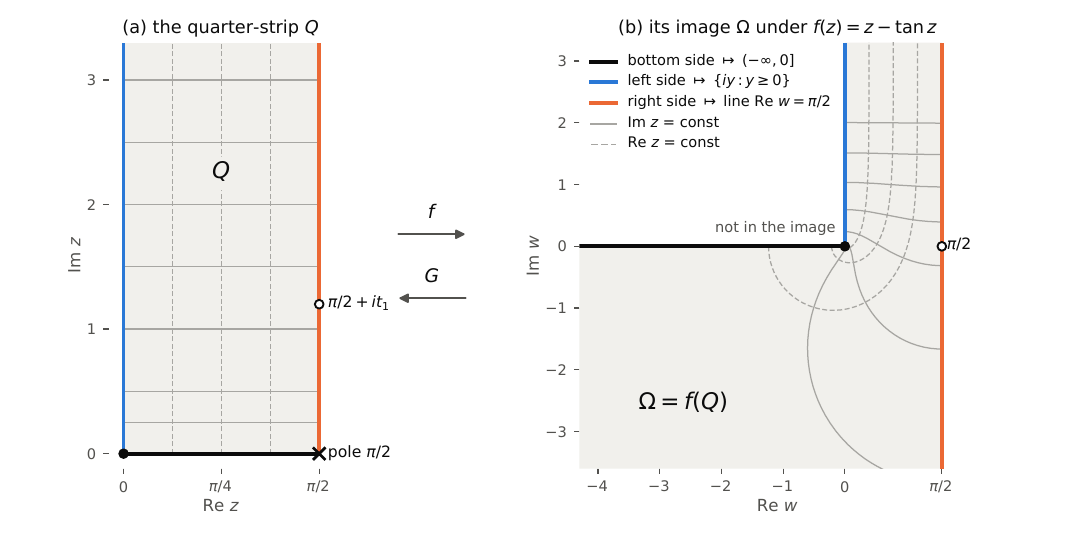}
\chgcaption
\caption{The quarter-strip of Lemma~\ref{lem:quarter}. (a) The quarter-strip
$Q$ and its three sides. (b) Its image $\Omega=f(Q)$. The bottom side is mapped
onto $(-\infty,0]$, the left side onto itself, and the right side onto the
whole line $\Re w=\pi/2$. The pole $\pi/2$ (cross) is sent to $\infty$, and the
point $\pi/2+it_1$ (white dot) to $\pi/2$. The thin curves are the images of
the segments $\Im z=0.25,\,0.5,\,1,\,1.5,\,2,\,2.5,\,3$ (solid) and of the
half-lines $\Re z=\pi/8,\,\pi/4,\,3\pi/8$ (dashed). The inverse of
$f\colon\overline{Q}\setminus\{\pi/2\}\to\overline{\Omega}$ is the branch $G$
used in the proofs of Theorems~\ref{thm:common} and~\ref{thm:model}.}
\label{fig:quarter-strip}
\end{figure}

\begin{proof}
	\textbf{(a).}
	On \([0,\pi/2)\), the function \(x\mapsto x-\tan x\) decreases
	strictly from \(0\) to \(-\infty\).
	On \([0,\infty)\), the function \(y\mapsto y-\tanh y\) increases
	strictly from \(0\) to \(+\infty\).
	The identity \(f(iy)=i(y-\tanh y)\) gives the assertion on the
	imaginary half-axis. On the right side of \(Q\), the mapping
	formula follows from \eqref{eq:h}, and bijectivity follows from
	Lemma~\ref{lem:h}\textup{(a)}.
	
	The limit at \(\pi/2\) follows because \(\pi/2\) is a pole.
	If \(|z|\to\infty\) in \(\overline Q\), then \(\Im z\to+\infty\).
	Lemma~\ref{lem:sin}\textup{(c)} therefore gives \(f(z)\to\infty\).
	
	\smallskip
	\noindent
\textbf{(b).}
	For \(z=x+iy\in Q\), we have
	\[
	\tan z=\frac{\sin 2x+i\sinh 2y}{\cos 2x+\cosh 2y}.
	\]
	\chg{Since \(0<x<\pi/2\) and \(y>0\), the denominator is positive,
	and so are \(\sin 2x\) and \(\sinh 2y\).} Thus \(\tan z\)
	lies in the first quadrant, and
	\begin{equation}\label{eq:quarter}
		\Re f(z)<x<\frac{\pi}{2},
		\qquad
		\Im f'(z)=-\Im(\tan^2 z)<0.
	\end{equation}
	Since \(Q\) is convex, for distinct \(z_1,z_2\in Q\),
	\[
	\frac{f(z_2)-f(z_1)}{z_2-z_1}
	=\int_0^1 f'\bigl(z_1+s(z_2-z_1)\bigr)\,ds.
	\]
	The integral has negative imaginary part by \eqref{eq:quarter}.
	Hence \(f\) is injective on \(Q\).
	
	By \textup{(a)}, \(f\) extends continuously to the spherical
	closure \(\widehat Q=\overline Q\cup\{\infty\}\), taking both
	\(\pi/2\) and \(\infty\) to \(\infty\). The image of the
	spherical boundary of \(Q\) is
	\[
	\Gamma=(-\infty,0]\cup\{iy:y\geq0\}\cup \chg{L_0}\cup\{\infty\}.
	\]
	We show that \(f(Q)\) is disjoint from \(\Gamma\).
	By \eqref{eq:quarter}, \(f(Q)\) is disjoint from
	\(\chg{L_0}\cup\{\infty\}\). Suppose \(f(z_0)=f(q)\) for some
	\(z_0\in Q\) and some \(q\) on the horizontal or left vertical
	side of \(Q\). Choose disjoint open discs \(D_0\) and \(D_q\)
	centred at \(z_0\) and \(q\), respectively, with \(D_0\subset Q\).
	The open mapping theorem gives a neighbourhood \(f(D_0)\) of
	\(f(q)\). Since \(q\in\overline{D_q\cap Q}\), continuity implies
	that \(f(D_0)\) meets \(f(D_q\cap Q)\), contradicting injectivity.
	
	Every spherical boundary point of \(f(Q)\) belongs to \(\Gamma\).
	Indeed, given \(f(z_j)\to w\in\partial f(Q)\) with \(z_j\in Q\),
	compactness of \(\widehat Q\) gives a subsequence converging to
	a point \(z\in\widehat Q\). By continuity, \(z\) maps to \(w\),
	so \(z\in\widehat Q\setminus Q\). Thus \(f(Q)\) is open and
	closed in \(\Ch\setminus\Gamma\). Since \(f(Q)\) is connected,
	it is one of the three components of this complement, namely
	\(\Omega\), the open second quadrant, or
	\(\{w\in\C:\Re w>\pi/2\}\).
	For sufficiently small \(t>0\), the expansion at \(0\) gives
	\[
	f\left(te^{i\pi/4}\right)
	=\frac{t^3}{3}e^{-i\pi/4}+O(t^5)\in\Omega.
	\]
	It follows that \(f(Q)=\Omega\). Holomorphicity and injectivity
	then give the asserted conformal equivalence.
	
	\smallskip
	\noindent
	\textbf{(c).}
	The boundary descriptions in \textup{(a)} show that the
	horizontal and left vertical sides have images meeting only
	at \(0\), their common endpoint. The image of the right
	vertical side is disjoint from both. Together with \textup{(b)},
	this gives a continuous bijection
	\[
	f\colon\overline Q\setminus\{\pi/2\}\longrightarrow
	\overline\Omega.
	\]
	If \(f(z_j)\to w\in\overline\Omega\), then \textup{(a)} implies
	that \((z_j)\) is bounded and stays a positive distance from
	\(\pi/2\). Every convergent subsequence therefore has limit
	\(f^{-1}(w)\), by continuity and injectivity. Hence
	\(z_j\to f^{-1}(w)\), which proves continuity of the inverse.
	
	\smallskip
	\noindent
	\textbf{(d).}
	The assertions follow by complex conjugation, since
	\(f\circ\tau=\tau\circ f\) by Lemma~\ref{lem:sym}.
\end{proof}

Let \(G\colon\overline\Omega\to\overline Q\setminus\{\pi/2\}\)
be the inverse in Lemma~\ref{lem:quarter}\textup{(c)} \chg{(see Figure~\ref{fig:quarter-strip})}.
Then \(G(0)=0\), and \(G|_\Omega\) is conformal onto \(Q\).
On \(\chg{L_0}\), we have
\[
G\left(\frac{\pi}{2}+it\right)
=\frac{\pi}{2}+ih_+^{-1}(t),\qquad t\in\R,
\]
where \(h_+^{-1}\) is the inverse of \(h|_{(0,\infty)}\).

\begin{lemma}\label{lem:bottcher}
	The following assertions hold.
	\begin{enumerate}
		\item[\textup{(a).}]
		The map \(f|_{\mathcal{U}_0}\colon\mathcal{U}_0\to\mathcal{U}_0\)
		is proper of degree \(3\). There is a unique conformal map
		\(B\colon\mathcal{U}_0\to\D\) satisfying
		\[
		B(f(z))=B(z)^3,\quad z\in\mathcal{U}_0,
		\qquad
		B'(0)=\frac{i}{\sqrt3}.
		\]
		Moreover, for \(z\in\mathcal{U}_0\),
		\[
		B(-z)=-B(z),\qquad
		B(\overline z)=-\overline{B(z)},\qquad
		B(-\overline z)=\overline{B(z)}.
		\]
		
		\item[\textup{(b).}]
		For every \(\theta\in\T\), the internal rays satisfy
		\[
		\begin{aligned}
			f(R(\theta))&=R(3\theta),&
			-R(\theta)&=R\left(\theta+\tfrac12\right),\\
			\tau(R(\theta))&=R\left(\tfrac12-\theta\right),&
			\sigma(R(\theta))&=R(-\theta),
		\end{aligned}
		\]
		with angles taken modulo \(1\). The rays on the coordinate
		axes are
		\[
		\begin{aligned}
			R(0)&=\{-iy:y>0\},&
			R\left(\frac12\right)&=\{iy:y>0\},\\
			R\left(\frac14\right)&=(0,x^*),&
			R\left(\frac34\right)&=(-x^*,0).
		\end{aligned}
		\]
		If \(\chg{X_j}\) denotes the \(j\)-th open quadrant in the usual
		counterclockwise order, then
		\[
		\begin{aligned}
			\mathcal{U}_0\cap \chg{X_1}&=\bigcup_{1/4<\theta<1/2}R(\theta),&
			\mathcal{U}_0\cap \chg{X_2}&=\bigcup_{1/2<\theta<3/4}R(\theta),\\
			\mathcal{U}_0\cap \chg{X_3}&=\bigcup_{3/4<\theta<1}R(\theta),&
			\mathcal{U}_0\cap \chg{X_4}&=\bigcup_{0<\theta<1/4}R(\theta).
		\end{aligned}
		\]
		In particular,
		\[
		\mathcal{U}_0^+=\bigcup_{0<\theta<1/2}R(\theta),
		\qquad
		\mathcal{U}_0^-=\bigcup_{1/2<\theta<1}R(\theta).
		\]
		
		\item[\textup{(c).}]
		The inverse \(B^{-1}\) extends continuously to
		\(\overline\D\) with values in \(\Ch\). The landing map
		\[
		\varphi\colon\T\to\partial\mathcal{U}_0,\qquad
		\varphi(\theta)=B^{-1}(e^{2\pi i\theta}),
		\]
		is continuous and surjective. If \(\varphi(\theta)\in\C\), then
		\[
		\varphi(3\theta)=f(\varphi(\theta)),
		\]
		where the right-hand side is \(\infty\) if \(\varphi(\theta)\)
		is a pole. The only poles that can lie in
		\(\overline{\mathcal{U}_0}\) are \(\pm\pi/2\). In particular,
		\[
		f\bigl(\partial\mathcal{U}_0\setminus
		\{\infty,\pm\pi/2\}\bigr)
		\subset\partial\mathcal{U}_0.
		\]
		For each \(v\in\partial\mathcal{U}_0\), the accesses from
		\(\mathcal{U}_0\) to \(v\) are in bijection with the angles
		\(\theta\in\T\) for which \(\varphi(\theta)=v\).
		
		\item[\textup{(d).}]
		We have \begin{align*}
			\varphi^{-1}(\{\infty\})=\left\{0,\frac12\right\}.
		\end{align*}
	\end{enumerate}
\end{lemma}

\begin{proof}
	\textbf{(a).}
	Suppose that \(z_j\in\mathcal{U}_0\) tends spherically to
	\(v\in\partial\mathcal{U}_0\). If \(v=\infty\), the inclusion
	\(\mathcal{U}_0\subset S_0\) gives \(|\Im z_j|\to\infty\).
	By Lemma~\ref{lem:sin}\textup{(c)}, we have \(f(z_j)\to\infty\).
	The same limit holds if \(v\) is a pole. If \(v\) is finite and
	regular for \(f\), then \(f(z_j)\to f(v)\in\mathcal{J}(f)\),
	by forward invariance of the Julia set at finite nonpoles.
	In every case, \(f(z_j)\) eventually leaves each compact subset
	of \(\mathcal{U}_0\). Compactness of the spherical closure of
	\(\mathcal{U}_0\) therefore gives properness.
	
	We next verify that \(0\) is the only zero of \(f\) in \(S_0\).
	By Lemma~\ref{lem:quarter}, the images of \(Q\) and \(\tau(Q)\)
	are \(\Omega\) and \(\tau(\Omega)\), respectively, both of
	which omit \(0\). Oddness gives the same conclusion on
	\(-Q\) and \(-\tau(Q)\). On the real interval
	\((-\pi/2,\pi/2)\), the function \(x-\tan x\) decreases
	strictly and vanishes at \(0\). Similarly,
	\(f(iy)=i(y-\tanh y)\) vanishes only at \(y=0\).
	This exhausts \(S_0\). Since \(f(z)=-z^3/3+O(z^5)\) at \(0\),
	the only preimage of \(0\) in \(\mathcal{U}_0\) has multiplicity
	\(3\). Thus the restriction has degree \(3\).
	
	Choose a Riemann map \(\chi\colon\D\to\mathcal{U}_0\) with
	\(\chi(0)=0\), and set \(g=\chi^{-1}\circ f\circ\chi\).
	The map \(g\) is proper and its only zero is at \(0\), of
	order \(3\). Hence \(g(w)/w^3\) extends to a zero-free
	holomorphic function on \(\D\), and properness implies that
	its modulus tends to \(1\) as \(|w|\to1\).
	Applying the maximum modulus principle to this function and
	its reciprocal gives \(g(w)=\lambda w^3\), with \(|\lambda|=1\).
	If \(\mu^2=\lambda\), then \(B=\mu\chi^{-1}\) satisfies
	\(B\circ f=B^3\).
	
	Any conformal map \(\widetilde B\) satisfying this equation
	has \(\widetilde B(0)=0\), since \(0\) is the only fixed point
	of \(w\mapsto w^3\) in \(\D\). Thus
	\(\widetilde B\circ B^{-1}\) is a rotation commuting with
	\(w\mapsto w^3\), and \(\widetilde B=\pm B\).
	Comparing the coefficients of \(z^3\) in \(B\circ f=B^3\),
	we obtain
	\[
	-\frac{B'(0)}{3}=B'(0)^3.
	\]
	Since \(B'(0)\neq0\), exactly one choice gives
	\(B'(0)=i/\sqrt3\).
	
	By Lemma~\ref{lem:sym}, the maps \(z\mapsto-B(-z)\) and
	\(z\mapsto-\overline{B(\overline z)}\) satisfy the same
	functional equation and normalization as \(B\).
	Uniqueness gives the first two symmetry identities, and
	their composition gives the third.
	
	\smallskip
	\noindent
	\textbf{(b).}
	The ray identities follow from \textup{(a)}.
	Since \(\sigma\) fixes \(i\R\), the value \(B(iy)\) is real.
	The expansion \(B(iy)=-y/\sqrt3+O(y^2)\) and injectivity
	give \(B(iy)\in(-1,0)\) for \(y>0\).
	As \(y\to+\infty\), the points \(iy\) leave every compact
	subset of \(\mathcal{U}_0\), so \(|B(iy)|\to1\).
	Consequently, \(B\) maps the positive imaginary half-axis
	onto \((-1,0)\), giving \(R(1/2)=\{iy:y>0\}\).
	Oddness gives \(R(0)=\{-iy:y>0\}\).
	
	For \(x\in(0,x^*)\), the symmetry under \(\tau\) gives
	\(B(x)\in i\R\). The expansion \(B(x)=ix/\sqrt3+O(x^2)\)
	and injectivity imply \(B(x)\in i(0,1)\).
	Since \(x^*\in\partial\mathcal{U}_0\), we have
	\(|B(x)|\to1\) as \(x\uparrow x^*\). Hence
	\(B((0,x^*))=i(0,1)\), giving \(R(1/4)=(0,x^*)\).
	Oddness gives \(R(3/4)=(-x^*,0)\).
	
	By Lemma~\ref{lem:axes}, these rays together with \(0\)
	exhaust \(\mathcal{U}_0\cap(\R\cup i\R)\).
	For \(j=0,1,2,3\), let
	\[
	\Sigma_j=
	\left\{re^{2\pi i\theta}:0<r<1,\
	\frac j4<\theta<\frac{j+1}{4}\right\}.
	\]
	Each \(B^{-1}(\Sigma_j)\) is connected and lies in a single
	open quadrant. Since
	\(B^{-1}(w)=-i\sqrt3\,w+O(w^2)\) at \(0\), these four images
	lie in the fourth, first, second, and third quadrants,
	respectively. They exhaust
	\(\mathcal{U}_0\setminus(\R\cup i\R)\), proving the quadrant
	identities. Adding the corresponding real ray in each
	half-plane gives the formulas for \(\mathcal{U}_0^\pm\).
	
	\smallskip
	\noindent
	\textbf{(c).}
	By Lemma~\ref{lem:lc}, \(\partial\mathcal{U}_0\) is locally
	connected. Choose a M\"obius map sending a point outside
	\(\overline{\mathcal{U}_0}\) to \(\infty\). The image of
	\(\mathcal{U}_0\) is then a bounded simply connected domain
	with locally connected boundary. Carath\'eodory's extension
	theorem \cite[Chapter~2]{Pom92} gives a continuous extension
	of the corresponding Riemann map to \(\overline\D\), mapping
	\(\partial\D\) onto the boundary. Returning to the original
	coordinates gives the extension of \(B^{-1}\) and the
	continuous surjection \(\varphi\).
	
	For \(\varphi(\theta)\in\C\), let \(r\uparrow1\) in
	\[
	f\bigl(B^{-1}(re^{2\pi i\theta})\bigr)
	=B^{-1}(r^3e^{6\pi i\theta}).
	\]
	Spherical continuity of \(f\) at \(\varphi(\theta)\) gives
	\(f(\varphi(\theta))=\varphi(3\theta)\), including when
	\(\varphi(\theta)\) is a pole. Since
	\(\mathcal{U}_0\subset S_0\), the only possible poles in its
	closure are \(\pm\pi/2\). Surjectivity of \(\varphi\) now
	gives the asserted boundary inclusion.
	
	By the Correspondence Theorem in \cite[Section~2]{BFJK17},
	accesses to \(v\) correspond bijectively to points of
	\(\partial\D\) at which the radial limit of \(B^{-1}\) equals
	\(v\). By continuity of the extension, these are precisely the
	points \(e^{2\pi i\theta}\) for which \(\varphi(\theta)=v\).
	
	\smallskip
	\noindent
\textbf{(d).}
	The imaginary rays in \textup{(b)} give
	\(\varphi(0)=\varphi(1/2)=\infty\).
	Suppose that an internal ray \(R(\theta)\) lands at \(\infty\).
	The real rays land at \(\pm x^*\). By reflecting in the real
	axis if necessary, we may therefore assume that \(R(\theta)\)
	lies in the upper half-plane. By \textup{(b)}, we may take
	\(\theta\in(1/4,3/4)\).
	
	Along this ray, \(\Im z\to+\infty\) as \(z\to\infty\), because
	the ray lies in \(S_0\). By Lemma~\ref{lem:sin}\textup{(c)},
	\(\Im f(z)\to+\infty\). Thus \(R(3\theta)\) also lands at
	\(\infty\) and meets the upper half-plane. The quadrant
	description in \textup{(b)} shows that it lies entirely in that
	half-plane. Iterating, we find that the representative
	\(\theta_n\in[0,1)\) of \(3^n\theta\) belongs to \((1/4,3/4)\)
	for every \(n\geq0\).
	
	Write \(\theta_n=\tfrac12+\delta_n\), where
	\(|\delta_n|<1/4\). Since
	\[
	\theta_{n+1}\equiv\tfrac12+3\delta_n\pmod 1,
	\qquad
	\tfrac12+3\delta_n\in(-\tfrac14,\tfrac54),
	\]
	and \(\theta_{n+1}\in(1/4,3/4)\), the two congruent numbers
	are equal. Thus \(\delta_{n+1}=3\delta_n\).
	The bound \(|3^n\delta_0|<1/4\) for all \(n\geq0\) gives
	\(\delta_0=0\). Hence the upper ray landing at \(\infty\)
	is \(R(1/2)\), and its reflection is \(R(0)\). This completes the proof.
\end{proof}

\chgnote{Lemma~\ref{lem:membership} is new as a lemma: its statement and its proof were the first
part of Remark~\ref{rem:membership}. The text of the proof is unchanged, except where it is marked.}

\chgbegin
\begin{lemma}\label{lem:membership}
	For \(z\in Q\cup\tau(Q)\), we have
	\begin{equation}\label{eq:membership-quarter}
		z\in\mathcal{U}_0
		\quad\Longleftrightarrow\quad
		f(z)\in\mathcal{U}_0.
	\end{equation}
\end{lemma}
\chgend

\begin{proof}
	To prove \chg{\eqref{eq:membership-quarter}} on \(Q\), note that Lemma~\ref{lem:bottcher}\textup{(b)}
	gives
	\[
	\mathcal{U}_0\cap\Omega
	=\bigcup_{\theta\in(3/4,1)\cup[0,1/2)}R(\theta).
	\]
	The angles on the right form a connected arc in \(\T\). Thus
	\(\mathcal{U}_0\cap\Omega\) is connected and has \(0\) in its
	closure. Since \(G\) is continuous at \(0\) and \(G(0)=0\), the
	set \(G(\mathcal{U}_0\cap\Omega)\) is also connected and has \(0\)
	in its closure. Every point of this set belongs to the attracting
	basin of \(0\), because its image under \(f\) lies in
	\(\mathcal{U}_0\). Moreover, \(G(\mathcal{U}_0\cap\Omega)\) meets
	the open neighbourhood \(\mathcal{U}_0\) of \(0\). It follows that
	\[
	G(\mathcal{U}_0\cap\Omega)\subset\mathcal{U}_0\cap Q.
	\]
	The reverse inclusion follows from
	\(f(\mathcal{U}_0\cap Q)\subset\mathcal{U}_0\cap\Omega\).
	This proves \eqref{eq:membership-quarter} on \(Q\). Since \(\tau\)
	commutes with \(f\) and preserves \(\mathcal{U}_0\), the same
	equivalence holds on \(\tau(Q)\).
\end{proof}

\begin{remark}\label{rem:membership}
	Together with Lemmas~\ref{lem:disc} and~\ref{lem:axes},
	\eqref{eq:membership-quarter} gives a test for membership in
	\(\mathcal{U}_0\). At each step, we first replace the current
	point \(z\) by \(\sigma(z)\) if \(\Re z<0\). We then apply the
	following rules.
	\begin{enumerate}
		\item[\textup{(i).}]
		If \(\Re z\geq\pi/2\), or if \(z\in\R\) and \(|z|\geq x^*\),
		then \(z\notin\mathcal{U}_0\).
		
		\item[\textup{(ii).}]
		If \(|z|<x^*\) or \(\Re z=0\), then \(z\in\mathcal{U}_0\).
		
		\item[\textup{(iii).}]
		In all other cases, \(z\in Q\cup\tau(Q)\). We replace \(z\)
		by \(f(z)\) and repeat the test.
	\end{enumerate}
	Reflection preserves membership by Lemma~\ref{lem:sym}, and the
	replacement in \textup{(iii)} preserves membership by
	\eqref{eq:membership-quarter}.
	
	For every starting point \(z\in\mathcal{F}(f)\), the test
	terminates after finitely many steps. Indeed, by
	Lemma~\ref{lem:sin}\textup{(d)}, the iterates of \(z\) converge
	to \(k\pi\) for some \(k\in\Z\). Since \(\sigma\) commutes
	with \(f\), after \(n\) applications of \(f\) the point tested is
	either \(f^n(z)\) or \(\sigma(f^n(z))\). If \(k=0\), its modulus
	is eventually less than \(x^*\), and \textup{(ii)} applies.
	If \(k\neq0\), its real part after reflection is eventually
	greater than \(\pi/2\), and \textup{(i)} applies. We used this
	test to produce \chg{Figures~\ref{fig:common}, \ref{fig:largest-disc}, \ref{fig:rays},
	\ref{fig:lamination} and~\ref{fig:limbs}}.
\end{remark}

\begin{lemma}\label{lem:separation}
	Let \(\theta,\theta'\in\T\) be distinct angles such that
	\[
	\varphi(\theta)=\varphi(\theta')=v\in\C.
	\]
	Then \(f^n(v)\in\{-\pi/2,\pi/2\}\) for some integer \(n\geq0\).
\end{lemma}

\begin{proof}
	Let \(a,b\in\T\) be distinct angles with
	\(\varphi(a)=\varphi(b)=w\in\C\). The rays \(R(a)\) and \(R(b)\)
	are disjoint and, together with their common endpoints \(0\) and
	\(w\), form the Jordan curve
	\[
	\Gamma=R(a)\cup R(b)\cup\{0,w\}.
	\]
	Let \(W\) be the bounded component of \(\C\setminus\Gamma\).
	The convex hull of \(\Gamma\) lies in the closed strip
	\(\{z\in\C:|\Re z|\leq\pi/2\}\). Since \(W\) is open and lies
	in this convex hull, \(W\subset S_0\).
	
	The two components of \(\T\setminus\{a,b\}\) determine two
	connected sectors in \(\mathcal{U}_0\setminus\Gamma\) via the
	B\"ottcher coordinate. Every sufficiently small disc centred at
	\(0\) lies in \(\mathcal{U}_0\) and meets both complementary
	components of \(\Gamma\). Hence one sector lies in \(W\), and
	the other lies in the unbounded complementary component. We write
	\(I(a,b)\) for the angular arc corresponding to the bounded sector,
	so that
	\[
	\mathcal{U}_0\cap W
	=\bigcup_{\alpha\in I(a,b)}R(\alpha).
	\]
	The rays \(R(0)\) and \(R(1/2)\) are unbounded by
	Lemma~\ref{lem:bottcher}\textup{(b)}. Thus \(I(a,b)\) is contained
	in either \((0,1/2)\) or \((1/2,1)\).
	
	Suppose that \(w\) is not a pole. Since \(W\subset S_0\) and
	\(\Gamma\setminus\{w\}\subset\mathcal{U}_0\), the function \(f\)
	is holomorphic on a neighbourhood of the compact set
	\(W\cup\Gamma\). In particular, \(f(W)\) is bounded. For every
	\(\alpha\in I(a,b)\),
	\[
	R(3\alpha)=f(R(\alpha))\subset f(W),
	\]
	so \(3\alpha\notin\{0,1/2\}\). By
	Lemma~\ref{lem:bottcher}\textup{(c)--(d)}, the images \(3a\)
	and \(3b\) also avoid these angles, since
	\[
	\varphi(3a)=\varphi(3b)=f(w)\in\C.
	\]
	A closed arc of length at least \(1/3\) maps onto \(\T\) under
	tripling, where arc length is normalized by \(|\T|=1\).
	Consequently, \(|I(a,b)|<1/3\), and tripling is injective on
	\(\overline{I(a,b)}\).
	
	The image of \(I(a,b)\) under tripling is therefore one of the two
	open arcs with endpoints \(3a\) and \(3b\). Every ray with angle
	in this image is contained in the bounded set \(f(W)\). For the
	Jordan curve formed by \(R(3a)\) and \(R(3b)\), the sector on
	the unbounded side contains \(R(0)\) and \(R(1/2)\), since
	neither angle is an endpoint. Hence the image arc corresponds
	to the bounded sector. We obtain
	\begin{equation}\label{eq:separation-growth}
		I(3a,3b)=\{3\alpha:\alpha\in I(a,b)\},
		\qquad
		|I(3a,3b)|=3|I(a,b)|.
	\end{equation}
	
	Now suppose that the forward orbit of \(v\) avoids
	\(\{-\pi/2,\pi/2\}\). By Lemma~\ref{lem:bottcher}\textup{(c)},
	each \(v_n=f^n(v)\) is finite and belongs to
	\(\partial\mathcal{U}_0\), with
	\[
	\varphi(3^n\theta)=\varphi(3^n\theta')=v_n, 
	\qquad n\geq0.
	\]
	The preceding argument shows inductively that the two angles
	remain distinct at every iterate. Applying
	\eqref{eq:separation-growth} repeatedly gives
	\[
	3^n|I(\theta,\theta')|
	=|I(3^n\theta,3^n\theta')|<\frac13,
	\qquad n\geq0.
	\]
	This contradicts \(|I(\theta,\theta')|>0\). Thus the orbit of
	\(v\) reaches one of the poles \(\pm\pi/2\).
\end{proof}

\begin{lemma}\label{lem:pullback}
	Let \(a,b\in\R\) satisfy \(a<b<a+\frac13\) and
	\(\varphi(a)=\varphi(b)=v\in\C\), with angles read modulo \(1\).
	Suppose that the projection of \((a,b)\) to \(\T\) contains
	neither \(0\) nor \(\frac12\). Then for each \(j\in\{0,1,2\}\),
	the rays \(R((a+j)/3)\) and \(R((b+j)/3)\) land at a common
	finite point \(v_j\), and \(f(v_j)=v\).
\end{lemma}

\begin{proof}
	Fix \(j\in\{0,1,2\}\) and set
	\[
	a'=\frac{a+j}{3},\qquad b'=\frac{b+j}{3},\qquad
	v_a=\varphi(a'),\qquad v_b=\varphi(b').
	\]
	If \(v_a=\infty\), then
	\(a'\in\{0,\frac12\}\) in \(\T\) by
	Lemma~\ref{lem:bottcher}\textup{(d)}. Since both angles are fixed
	by tripling, this gives \(\varphi(a)=\infty\), a contradiction.
	If \(v_a\) is a pole, Lemma~\ref{lem:bottcher}\textup{(c)} again
	gives \(\varphi(a)=\infty\). The same argument applies to \(v_b\).
	Thus \(v_a\) and \(v_b\) are finite nonpoles, and
	\begin{equation}\label{eq:pullback-images}
		f(v_a)=f(v_b)=v.
	\end{equation}
	
	Let \(W\) be the bounded component of the complement of
	\[
	\Gamma=R(a)\cup R(b)\cup\{0,v\}.
	\]
	As in the proof of Lemma~\ref{lem:separation}, we have
	\(W\subset S_0\). The sector
	\[
	\Sigma=\bigcup_{a<\alpha<b}R(\alpha)
	\]
	is precisely \(\mathcal{U}_0\cap W\), since the complementary
	angular arc contains the angles \(0\) and \(1/2\) of the two
	unbounded rays. By Lemma~\ref{lem:sin}\textup{(a)}, the only
	singular value in \(S_0\) is \(0\), which lies on \(\Gamma\).
	Thus \(W\) is a simply connected domain disjoint from \(\Sing(f)\).
	The inverse-branch theorem implies that every component of
	\(f^{-1}(W)\) maps conformally onto \(W\).
	
	Put
	\[
	\Sigma'=\bigcup_{a'<\alpha<b'}R(\alpha).
	\]
	In the B\"ottcher coordinate, cubing maps the sector with angles
	\([a',b']\), with the origin omitted, homeomorphically onto the
	sector with angles \([a,b]\). Hence \(f\) maps
	\(\Sigma'\cup R(a')\cup R(b')\) homeomorphically onto
	\(\Sigma\cup R(a)\cup R(b)\). Denote its inverse by \(\iota\).
	
	Let \(V\) be the component of \(f^{-1}(W)\) containing
	\(\Sigma'\), and let \(F=(f|_V)^{-1}\). Then \(F=\iota\) on
	\(\Sigma\). Every point of \(R(a)\cup R(b)\) has a neighbourhood
	contained in \(\mathcal{U}_0\), and the part of such a
	neighbourhood in \(W\) lies in \(\Sigma\). Therefore \(F\)
	extends continuously to \(W\cup R(a)\cup R(b)\) by the boundary
	values of \(\iota\).
	
	We now compare the limits of \(F\) along the two rays at \(v\).
	By the Carath\'eodory--Osgood theorem \cite[Chapter~2]{Pom92},
	there is a conformal map \(\Phi\colon\D\to W\) extending to
	a homeomorphism \(\overline\D\to W\cup\Gamma\), with
	\(\Phi(1)=v\). For sufficiently small \(s>0\), set
	\[
	K_s=\Phi\bigl(\{\zeta\in\overline\D:|\zeta-1|=s\}\bigr).
	\]
	The interior of this arc lies in \(W\), and its endpoints
	\(e_s^a\) and \(e_s^b\) lie on \(R(a)\) and \(R(b)\),
	respectively. By continuity of \(\Phi\) at \(1\), the arcs
	\(K_s\) approach \(v\) uniformly as \(s\downarrow0\).
	The boundary values of \(F\) give
	\[
	F(e_s^a)\longrightarrow v_a,\qquad
	F(e_s^b)\longrightarrow v_b.
	\]
	
	Suppose that \(v_a\neq v_b\). Both points belong to
	\(\partial\mathcal{U}_0\subset\mathcal{J}(f)\), and hence
	are not critical points by Lemma~\ref{lem:sin}\textup{(a)}.
	Choose disjoint neighbourhoods \(D_a\) and \(D_b\) of \(v_a\)
	and \(v_b\), respectively, on which \(f\) is univalent.
	Since \(v\notin\Sing(f)\) and \(\Sing(f)\) is closed in \(\C\),
	we may choose \(\delta>0\) such that
	\[
	D(v,\delta)\subset f(D_a)\cap f(D_b),
	\qquad
	D(v,\delta)\cap\Sing(f)=\varnothing.
	\]
	The inverse branches on \(D(v,\delta)\) with values \(v_a\)
	and \(v_b\) at \(v\) have images in distinct components of
	\(f^{-1}(D(v,\delta))\).
	
	For sufficiently small \(s\), the arc \(K_s\) lies in
	\(D(v,\delta)\). Since \(f\circ F\) is the identity on
	\(K_s\), the lift \(F(K_s)\) is a connected subset of
	\(f^{-1}(D(v,\delta))\). Its endpoints lie in the two distinct
	components just described, by the endpoint limits and local
	univalence. This is impossible. Hence \(v_a=v_b\), and
	\eqref{eq:pullback-images} gives \(f(v_j)=v\) for their common
	value \(v_j\). This completes the proof.
\end{proof}

\section{Proofs of the main results}\label{sec:proofs}

We use the notation of Section~\ref{subsec:setting} and
Lemmas~\ref{lem:quarter} and~\ref{lem:bottcher}.

\begin{proof}[\bf Proof of Theorem~\ref{thm:common}]
	Set
	\[
	E=\left\{t\in\R:\frac{\pi}{2}+it\in\partial\mathcal{U}_0\right\}.
	\]
	The set \(E\) is closed because \(\partial\mathcal{U}_0\) is closed
	in \(\Ch\) and \(t\mapsto\pi/2+it\) is continuous.
	
	\smallskip
	\noindent
	{\bf Step 1.} We show that the pole \(\pi/2\) belongs to \(\partial\mathcal{U}_0\).	\chg{Here we follow} the inverse-curve construction in the proof of
	\cite[Example~7.2]{BFJK17}. By Lemma~\ref{lem:axes}, the negative
	imaginary half-axis lies in \(\mathcal{U}_0\), and by definition it
	also lies in \(\Omega\). For \(s>0\), set
	\[
	\gamma(s)=G(-is).
	\]
	Then \(\gamma(s)\in Q\), \(f(\gamma(s))=-is\), and
	\chg{Lemma~\ref{lem:membership}} gives \(\gamma(s)\in\mathcal{U}_0\).
	By continuity of \(G\), we have \(\gamma(s)\to G(0)=0\) as
	\(s\downarrow0\).
	
	We claim that \(\gamma(s)\to\pi/2\) as \(s\to\infty\).
	If \(\gamma(s_j)\to\infty\) for some sequence \(s_j\to\infty\),
	then \(\Im\gamma(s_j)\to+\infty\), since \(\gamma(s_j)\in Q\).
	Lemma~\ref{lem:sin}\textup{(c)} would then give
	\(\Im f(\gamma(s_j))\to+\infty\), whereas
	\(f(\gamma(s_j))=-is_j\).
	If \(\gamma(s_j)\) converged to a finite point of
	\(\overline Q\setminus\{\pi/2\}\), its image under \(f\) would
	converge to a finite point by continuity, again a contradiction.
	Compactness of the spherical closure of \(Q\) now gives
	\(\gamma(s)\to\pi/2\). Since \(\pi/2\in\mathcal{J}(f)\), we
	obtain \(\pi/2\in\partial\mathcal{U}_0\), and hence \(0\in E\).
	
	\smallskip
	\noindent {\bf Step 2}. Now we show that both inverse branches of \(h\) map \(E\) into \(E\).	Let \(t\in E\) and set \(q=\pi/2+it\). Choose \(z_j\in\mathcal{U}_0\)
	with \(z_j\to q\). Since \(\mathcal{U}_0\subset S_0\), for all
	sufficiently large \(j\) we have \(0<\Re z_j<\pi/2\), so
	\(z_j\in\mathcal{U}_0\cap\Omega\). By
	\chg{Lemma~\ref{lem:membership}}, \(G(z_j)\in\mathcal{U}_0\).
	Continuity of \(G\) on the finite-plane closure of \(\Omega\)
	gives
	\[
	G(z_j)\longrightarrow G(q)
	=\frac{\pi}{2}+i h_+^{-1}(t).
	\]
	The limit lies on \(\chg{L_0}\subset\mathcal{J}(f)\), so it belongs to
	\(\partial\mathcal{U}_0\). Thus \(h_+^{-1}(t)\in E\).
	By Lemma~\ref{lem:sym}, complex conjugation preserves
	\(\mathcal{U}_0\), and hence \(E=-E\). Oddness of \(h\) now gives
	\[
	h_-^{-1}(t)=-h_+^{-1}(-t)\in E.
	\]
	
	\smallskip
	\noindent
	{\bf Step 3.} Both vertical sides of \(S_0\) lie in
		\(\partial\mathcal{U}_0\).
	By Steps~1 and~2 and Lemma~\ref{lem:h}\textup{(b)}, \(E\) contains
	the dense set \(\Pi\). Since \(E\) is closed, \(E=\R\), which gives
	\(\chg{L_0}\subset\partial\mathcal{U}_0\). The identities
	\(-\mathcal{U}_0=\mathcal{U}_0\) and \(-\chg{L_0}=\chg{L_{-1}}\) from
	Lemma~\ref{lem:sym} give \(\chg{L_{-1}}\subset\partial\mathcal{U}_0\).
	
	\smallskip
	\noindent
	{\bf Step 4.} We find the intersections of basin closures.
	Translation by \(k\pi\) gives
	\[
	\chg{L_{k-1}}\cup \chg{L_k}\subset\partial\mathcal{U}_k,
	\qquad k\in\Z.
	\]
	Since \(\ell_k\subset\mathcal{U}_k\) is unbounded, we also have
	\(\infty\in\partial\mathcal{U}_k\). The inclusion
	\(\mathcal{U}_k\subset S_k\) gives
	\[
	\overline{\mathcal{U}_k}
	\subset\overline{S_k}^{\,\C}\cup\{\infty\},
	\]
	where \(\overline{S_k}^{\,\C}\) denotes closure in the finite plane.
	The finite-plane closures of adjacent strips meet along their
	common vertical side, and those of nonadjacent strips are disjoint.
	Together with the boundary inclusions, we obtain
	\[
	\overline{\mathcal{U}_j}\cap\overline{\mathcal{U}_k}
	=\partial\mathcal{U}_j\cap\partial\mathcal{U}_k
	=
	\begin{cases}
		\chg{L_{\min\{j,k\}}}\cup\{\infty\}, & |j-k|=1,\\[2pt]
		\{\infty\}, & |j-k|\geq2.
	\end{cases}
	\]
	This completes the proof.
\end{proof}

\begin{proof}[\bf Proof of Proposition~\ref{prop:disc}]
	By translation, it suffices to consider \(k=0\).
	Lemma~\ref{lem:disc}\textup{(a)--(c)} gives the stated inequalities
	and the inclusion \(D(0,x^*)\subset\mathcal{U}_0\).
	Every disc centred at \(0\) with radius greater than \(x^*\)
	contains \(x^*\), which belongs to \(\partial\mathcal{U}_0\)
	by Lemma~\ref{lem:disc}\textup{(d)}. Thus \(x^*\) is the maximal
	radius. The identity \(\mathcal{U}_0\cap\R=(-x^*,x^*)\) follows
	from Lemma~\ref{lem:axes}.
\end{proof}

\begin{proof}[\bf Proof of Theorem~\ref{thm:model}]
	{\bf (a).} The four ray identities follow from
	Lemma~\ref{lem:bottcher}\textup{(b)}. Taking the terminal
	endpoints in \(\Ch\) gives the corresponding landing points.
	
	\smallskip
	\noindent
	{\bf (b).}
	Lemma~\ref{lem:bottcher}\textup{(d)} gives the fibre over
	\(\infty\). To determine the fibres over the poles, consider the
	curve \(\gamma=G(R(0))\) constructed in Step~1 of the proof of
	Theorem~\ref{thm:common}. It lies in \(\mathcal{U}_0\cap Q\)
	and lands at \(\pi/2\). The map \(B\) sends \(\gamma\) into the
	sector of angles \((1/4,1/2)\) by
	Lemma~\ref{lem:bottcher}\textup{(b)}. Since \(f(\gamma)=R(0)\),
	cubing maps \(B(\gamma)\) onto \((0,1)\).
	Of the three open radii with angles \(0\), \(1/3\), and \(2/3\)
	that map onto \((0,1)\), only the radius with angle \(1/3\)
	lies in this sector. Cubing is injective on that radius, so
	\(\gamma=R(1/3)\). The ray symmetries now give
	\[
	\varphi\left(\frac16\right)
	=\varphi\left(\frac13\right)=\frac{\pi}{2},
	\qquad
	\varphi\left(\frac23\right)
	=\varphi\left(\frac56\right)=-\frac{\pi}{2}.
	\]
	Conversely, if \(\varphi(\theta)=\pm\pi/2\), then
	\(\varphi(3\theta)=\infty\) by Lemma~\ref{lem:bottcher}\textup{(c)}.
	Thus
	\[
	\theta\in\left\{0,\frac16,\frac13,\frac12,
	\frac23,\frac56\right\}.
	\]
	The angles \(0\) and \(1/2\) land at \(\infty\), and the other
	four angles have the landing points computed above. This determines
	both pole fibres.
	
	\smallskip
	\noindent
	{\bf (c).}
	Let \(\Lambda_n\) denote the set of leaves of level \(n\) in
	\eqref{eq:leaves}, with \(\Lambda_0=\{\{0,1/2\}\}\).
	We record two facts about the positive-level leaves.
	
	\smallskip
	\noindent
	{\bf (L1).}
	If \(\{a,b\}\in\Lambda_n\), \(n\geq1\), write
	\[
	a=\frac{m}{2\cdot3^n},\qquad
	b=\frac{m+1}{2\cdot3^n},\qquad m\equiv1\pmod3.
	\]
	The open arc \((a,b)\) contains neither \(0\) nor \(1/2\),
	because both are points of the same grid. The leaves in
	\(\Lambda_{n+1}\) are exactly the pairs
	\[
	\left\{\frac{a+j}{3},\frac{b+j}{3}\right\},
	\qquad \{a,b\}\in\Lambda_n,\quad j\in\{0,1,2\}.
	\]
	Indeed, the left numerator at level \(n+1\) is
	\(m+2\cdot3^n j\), which is congruent to \(1\) modulo \(3\).
	Conversely, division with remainder by \(2\cdot3^n\) gives
	this representation for each admissible numerator.
	
	\smallskip
	\noindent
	{\bf (L2).}
	An angle \(l/(2\cdot3^n)\) with \(n\geq1\) and \(3\nmid l\)
	belongs to exactly one leaf. At level \(n\), it is a left
	endpoint if \(l\equiv1\pmod3\) and a right endpoint if
	\(l\equiv2\pmod3\). The exponent of \(3\) in the reduced
	denominator determines \(n\). These angles are precisely the
	positive-level endpoints, so distinct leaves have no common endpoint.
	
	By \textup{(b)}, the two rays associated with each leaf in
	\(\Lambda_0\cup\Lambda_1\) land together, and the level-one landing
	points are finite. For a leaf in \(\Lambda_n\), \(n\geq1\), the
	representatives in \textup{(L1)} satisfy
	\(b-a=1/(2\cdot3^n)<1/3\).
	Lemma~\ref{lem:pullback} and \textup{(L1)} therefore give, by
	induction, a common finite landing point for the two rays of each
	positive-level leaf.
	
	Conversely, let distinct angles \(\theta,\theta'\) land at a
	common point \(v\). If \(v=\infty\), part \textup{(b)} gives
	\(\{\theta,\theta'\}=\{0,1/2\}\). If \(v\) is finite, let
	\(n\geq0\) be the first time its orbit reaches one of the poles
	\(\pm\pi/2\), as guaranteed by Lemma~\ref{lem:separation}.
	The landing-map identity gives
	\[
	\varphi(3^n\theta)=\varphi(3^n\theta')=f^n(v).
	\]
	By \textup{(b)}, the angle \(3^n\theta\) belongs to
	\(\{1/6,1/3,2/3,5/6\}\) in \(\T\). Thus
	\(\theta=l/(2\cdot3^{n+1})\) for some \(l\in\Z\) with
	\(3\nmid l\). By \textup{(L2)}, \(\theta\) belongs to a unique
	leaf \(\{\theta,\theta''\}\). The induction above gives
	\(\varphi(\theta'')=v\).
	
	To show that \(\theta'=\theta''\), we prove that at most two
	rays land at \(v\). Up to time \(n-1\), the orbit of \(v\)
	consists of finite nonpoles in \(\mathcal{J}(f)\).
	All critical points lie in \(\mathcal{F}(f)\), so \(f^n\) is
	holomorphic and locally injective at \(v\).
	If three rays landed at \(v\), choose terminal segments of all
	three in a neighbourhood on which \(f^n\) is injective.
	Their images would be pairwise disjoint terminal segments of
	rays landing at \(f^n(v)\). Since two terminal segments of the
	same ray intersect, the three image rays would have distinct
	angles, contradicting \textup{(b)}. Hence
	\(\{\theta,\theta'\}\) is a leaf.
	
	It follows that each fibre of \(\varphi\) is either a leaf or a
	singleton corresponding to an angle that belongs to no leaf.
	The induced map from the quotient of \(\T\) onto
	\(\partial\mathcal{U}_0\) is a continuous bijection from a compact
	space to a Hausdorff space, and hence a homeomorphism.
	
	By Lemma~\ref{lem:bottcher}\textup{(c)}, the number of accesses to
	a point equals the cardinality of its fibre. Thus \(\infty\)
	has two accesses. If a finite boundary point \(v\) first reaches
	one of the poles at time \(n\), choose
	\(\theta\in\varphi^{-1}(\{v\})\). As above, \(\theta\) is an
	endpoint of a level-\((n+1)\) leaf, so \(v\) has two accesses.
	The converse follows from Lemma~\ref{lem:separation}.
	
	\smallskip
	\noindent
	{\bf (d).}
	Set
	\[
	\Theta_0=\displaystyle\left\{\theta\in\left[0,\frac12\right]:
	\varphi(\theta)\in \chg{L_0}\cup\{\infty\}\right\}.
	\]
	This set is closed, and \textup{(b)} gives
	\(0,1/6,1/3,1/2\in\Theta_0\). 
	
	\chgdel{We now discuss the following steps.}
	
	\smallskip
	\noindent
	{\bf Step I.}
	Let \(W\) be the bounded complementary component of the Jordan
	curve
	\[
	\Gamma=R\left(\frac16\right)\cup R\left(\frac13\right)
	\cup\left\{0,\frac{\pi}{2}\right\}.
	\]
	As in the proof of Lemma~\ref{lem:separation}, \(R(\theta)\subset W\)
	for \(1/6<\theta<1/3\), and \(W\subset S_0\). Since both rays
	lie in \(\mathcal{U}_0\subset S_0\),
	\[
	\overline W\cap \chg{L_0}=\Gamma\cap \chg{L_0}=\left\{\frac{\pi}{2}\right\}.
	\]
	For \(1/6<\theta<1/3\), the landing point belongs to the bounded
	set \(\overline W\), and \textup{(b)} excludes \(\pi/2\) as its
	landing point. Hence \(\Theta_0\cap(1/6,1/3)=\varnothing\).
	
	\smallskip
	\noindent
	{\bf Step II.}
	On the two open outer intervals, define
	\[
	\theta^\sharp=
	\begin{cases}
		3\theta, & \displaystyle0<\theta<\frac{1}{6},\vspace{2mm}\\
		3\theta-1, & \displaystyle\frac{1}{3}<\theta<\frac{1}{2}.
	\end{cases}
	\]
	In either case, \(\theta^\sharp\in(0,1/2)\), and \textup{(b)}
	shows that \(\varphi(\theta)\) is finite and is not a pole.
	Therefore \(f(\varphi(\theta))=\varphi(\theta^\sharp)\).
	If \(\varphi(\theta)\in \chg{L_0}\), then
	\(\varphi(\theta^\sharp)\in \chg{L_0}\) by \eqref{eq:h}.
	
	For the converse, suppose that \(\varphi(\theta^\sharp)\in \chg{L_0}\).
	If \(1/3<\theta<1/2\), then \(R(\theta)\subset Q\) by
	Lemma~\ref{lem:bottcher}\textup{(b)}. By
	Lemma~\ref{lem:quarter}, the preimage of \(\chg{L_0}\) in the
	finite-plane closure of \(Q\), with \(\pi/2\) omitted, is its
	right vertical half-line. Hence \(\varphi(\theta)\in \chg{L_0}\).
	For \(0<\theta<1/6\), the same argument applies in \(\tau(Q)\).
	Since neither angle lands at \(\infty\), we have
	\[
	\theta\in\Theta_0\quad\Longleftrightarrow\quad
	\theta^\sharp\in\Theta_0.
	\]
	
	\smallskip
	\noindent
	{\bf Step III.}
	Extend the two formulas for \(\theta^\sharp\) to
	\([0,1/6]\) and \([1/3,1/2]\). Under \(u=2\theta\), the
	resulting branches are \(u\mapsto3u\) on \([0,1/3]\) and
	\(u\mapsto3u-2\) on \([2/3,1]\). Thus \(\frac12 C\) is exactly
	the set of angles whose iterates under the two-branch map never
	enter \((1/6,1/3)\).
	
	If \(\theta\notin\frac12 C\), some iterate first enters
	\((1/6,1/3)\). The earlier iterates lie in the open outer
	intervals, since the four endpoints have orbits that stay in
	the domain of the map. \chg{Steps~I and~II}
	then give \(\theta\notin\Theta_0\).
	Conversely, each endpoint of a complementary interval of
	\(\frac12 C\) maps to \(1/6\) or \(1/3\) after finitely many
	iterations, with any earlier iterates in the open outer
	intervals. By \chg{Step~II}, each such endpoint belongs to
	\(\Theta_0\). These endpoints are dense in \(\frac12 C\),
	and \(\Theta_0\) is closed. Thus \(\Theta_0=\frac12 C\).
	
	\smallskip
	\noindent
	{\bf Step IV.}
	If \(1/2<\theta<1\), then \(R(\theta)\subset\mathcal{U}_0^-\)
	by Lemma~\ref{lem:bottcher}\textup{(b)}. Its landing point is
	finite by \textup{(b)} and lies in the closed left half-plane.
	Thus every angle landing on \(\chg{L_0}\) belongs to \(\Theta_0\).
	Since \(\chg{L_0}\subset\partial\mathcal{U}_0\) by
	Theorem~\ref{thm:common} and \(\varphi\) is surjective, every
	point of \(\chg{L_0}\) is attained on \(\Theta_0\). Together with
	\(\varphi(0)=\infty\), this gives
	\[
	\varphi^{-1}\bigl(\chg{L_0}\cup\{\infty\}\bigr)=\tfrac12 C,
	\qquad
	\varphi\bigl(\tfrac12 C\bigr)=\chg{L_0}\cup\{\infty\}.
	\]
	
	\smallskip
	\noindent
	{\bf Step V.}
	By \textup{(c)}, distinct angles of \(\frac12 C\) have the same
	image precisely when they form a leaf. The level-zero leaf is
	\(\{0,1/2\}\). For a level-\(n\) leaf in \([0,1/2]\), with
	\(n\geq1\), doubling the endpoints gives
	\[
	u_1=\frac{3q+1}{3^n},\qquad
	u_2=\frac{3q+2}{3^n},\qquad 0\leq q<3^{n-1}.
	\]
	Write \(d_1,\ldots,d_{n-1}\) for the ternary digits of \(q\),
	including leading zeros. Then \(u_1\) has the ternary expansion
	\(0.d_1\cdots d_{n-1}0222\ldots\), and \(u_2\) has the
	expansion \(0.d_1\cdots d_{n-1}2000\ldots\).
	Both endpoints belong to \(C\) precisely when every digit of
	the prefix \(d_1\cdots d_{n-1}\) is \(0\) or \(2\).
	In that case, \((u_1,u_2)\) is the open middle third removed
	at stage \(n\) from the interval with this prefix. Conversely,
	every complementary interval of \(C\) arises from such a
	prefix. Dividing its endpoints by two gives the claimed
	description of the positive-level identifications in
	\(\frac12 C\). This completes the proof.
\end{proof}

\begin{proof}[\bf Proof of Corollary~\ref{cor:doubling}]
	The Cantor function \(\kappa\) maps \(C\) continuously onto \([0,1]\).
	Two distinct points of \(C\) have the same image under \(\kappa\)
	precisely when they are the endpoints of a complementary interval
	of \(C\). Moreover,
	\[
	\kappa(3u)=2\kappa(u)
	\quad\left(u\in C\cap[0,\tfrac13]\right),
	\qquad
	\kappa(3u-2)=2\kappa(u)-1
	\quad\left(u\in C\cap[\tfrac23,1]\right).
	\]
	Define \(\Psi\colon\frac12 C\to\T\) by
	\(\Psi(\theta)=\kappa(2\theta)\pmod{1}\). Since \(\Psi\) is a
	continuous surjection from a compact space onto a Hausdorff space,
	it is a quotient map. By Theorem~\ref{thm:model}\textup{(d)},
	the fibres of \(\Psi\) coincide with those of
	\(\varphi|_{\frac12 C}\). In particular, reduction modulo \(1\)
	identifies \(\Psi(0)\) and \(\Psi(1/2)\), and both angles land at
	\(\infty\). Thus there is a unique continuous bijection
	\(H\colon\T\to \chg{L_0}\cup\{\infty\}\) satisfying
	\[
	H\circ\Psi=\varphi|_{\frac12 C}.
	\]
	Compactness of \(\T\) and the Hausdorff property of the target
	imply that \(H\) is a homeomorphism.
	
	Let \(x=\Psi(\theta)\), where \(\theta\in\frac12 C\), and set
	\[
	\theta^\sharp=
	\begin{cases}
		3\theta, & \displaystyle\theta\in\frac12 C\bigcap \left[0,\frac16\right],\\
		3\theta-1, & \displaystyle\theta\in\frac12 C\bigcap\left[\frac13,\frac12\right].
	\end{cases}
	\]
	The functional equations for \(\kappa\) give
	\(\Psi(\theta^\sharp)=2x\) in \(\T\). If \(\varphi(\theta)\) is
	finite, then Lemma~\ref{lem:bottcher}\textup{(c)} gives
	\(\varphi(\theta^\sharp)=\widehat f_0(\varphi(\theta))\), including
	when \(\varphi(\theta)=\pi/2\). If \(\varphi(\theta)=\infty\),
	then \(\theta\in\{0,1/2\}\) by
	Lemma~\ref{lem:bottcher}\textup{(d)}. Both angles are fixed by
	\(\theta\mapsto\theta^\sharp\), so the same identity holds in
	this case. Consequently,
	\[
	H(2x)=\varphi(\theta^\sharp)
	=\widehat f_0(\varphi(\theta))
	=\widehat f_0(H(x)).
	\]
	This completes the proof.
\end{proof}

\begin{proof}[\bf Proof of Corollary~\ref{cor:harmonic}]
	{\bf (a).}
	By Theorem~\ref{thm:model}\textup{(d)},
	\[
	\varphi^{-1}\bigl(\chg{L_0}\cup\{\infty\}\bigr)=\frac12 C
	\qquad\text{in }\T.
	\]
	Since \(\sigma(R(\theta))=R(-\theta)\) by
	Lemma~\ref{lem:bottcher}\textup{(b)}, and since
	\(\sigma(\chg{L_0})=\chg{L_{-1}}\) and \(1-C=C\), we obtain
	\[
	\varphi^{-1}\bigl(\chg{L_{-1}}\cup\{\infty\}\bigr)
	=-\frac12 C=\frac12+\frac12 C
	\qquad\text{in }\T.
	\]
	This gives the asserted formula for \(\Theta\).
	The set \(C\) has Lebesgue measure zero and Hausdorff dimension
	\(\log 2/\log 3\) \cite[Section~3.3]{Fal14}. Scaling, translation,
	and passage to \(\T\) preserve these properties for each copy
	of \(C\) in \(\Theta\). Hence \(\Leb(\Theta)=0\) and
	\(\dim_{\mathrm H}\Theta=\log 2/\log 3\). Moreover, \(\Theta\)
	is compact and has no isolated points. Its measure zero implies
	that it contains no nondegenerate arc of \(\T\), so it is totally
	disconnected. Thus \(\Theta\) is a Cantor set.
	
	\smallskip
	\noindent
	{\bf (b).}
	By Lemma~\ref{lem:bottcher}\textup{(c)}, \(B^{-1}\) extends
	continuously to \(\overline{\D}\), with boundary map \(\varphi\).
	Also, \(B^{-1}(0)=0\). Let
	\(u\colon\partial\mathcal{U}_0\to\R\) be continuous, and let
	\(P[u\circ\varphi]\) denote the Poisson integral on \(\D\) of
	the corresponding boundary function. Then
	\(P[u\circ\varphi]\circ B\) is harmonic in \(\mathcal{U}_0\)
	and tends to \(u(v)\) as \(z\to v\) within \(\mathcal{U}_0\),
	for every \(v\in\partial\mathcal{U}_0\). Indeed, every
	accumulation point of \(B(z)\) as \(z\to v\) lies on
	\(\partial\D\) and is mapped to \(v\) by the continuous
	extension of \(B^{-1}\). Thus \(P[u\circ\varphi]\circ B\)
	solves the Dirichlet problem with data \(u\). Evaluating at
	\(0\) gives
	\[
	\int_{\partial\mathcal{U}_0}u\,d\omega_0
	=\int_{\T}u\circ\varphi\,d\!\Leb.
	\]
	By uniqueness in the Riesz representation theorem, it follows that
	\[
	\omega_0(E)=\Leb\bigl(\varphi^{-1}(E)\bigr)
	\]
	for every Borel set \(E\subset\partial\mathcal{U}_0\).
	In particular, \textup{(a)} gives
	\[
	\omega_0(\chg{L_{-1}}\cup \chg{L_0}\cup\{\infty\})=\Leb(\Theta)=0.
	\]
	
	Translation by \(k\pi\) carries \(\mathcal{U}_0\) onto
	\(\mathcal{U}_k\), sends \(0\) to \(k\pi\), and maps \(\chg{L_j}\)
	onto \(\chg{L_{j+k}}\). Conformal invariance of harmonic measure
	therefore gives
	\[
	\omega_k(\chg{L_{k-1}}\cup \chg{L_k}\cup\{\infty\})=0
	\qquad(k\in\Z).
	\]
	Applying this identity to \(k\) and \(k+1\) shows that
	\(\chg{L_k}\cup\{\infty\}\) has harmonic measure zero in both
	\(\mathcal{U}_k\) and \(\mathcal{U}_{k+1}\). Since the finite
	boundary of \(\mathcal{U}_k\) lies in
	\(S_k\cup \chg{L_{k-1}}\cup \chg{L_k}\), the measure \(\omega_k\) is carried
	by \(\partial\mathcal{U}_k\cap S_k\).
	
	\smallskip
	\noindent
	{\bf \chg{(c).}}
	Let \(V\) be the set of points of \(\partial\mathcal{U}_0\)
	with two accesses from \(\mathcal{U}_0\), and let \(\chg{A}\) be
	the union of all leaves in \eqref{eq:leaves}. By
	Theorem~\ref{thm:model}\textup{(c)} and
	Lemma~\ref{lem:bottcher}\textup{(c)}, we have
	\(\varphi^{-1}(V)=\chg{A}\), and every boundary point outside \(V\)
	has exactly one access. Since \(\chg{A}\) is countable, so is
	\(V=\varphi(\chg{A})\). In particular, \(V\) is Borel, and
	\[
	\omega_0(V)=\Leb(\chg{A})=0.
	\]
	Translation by \(k\pi\) preserves accesses and carries
	\(\omega_0\) to \(\omega_k\), which proves the assertion for
	every \(k\in\Z\).
	
	Finally, for each Borel set \(E\subset\partial\mathcal{U}_k\),
	the function \(z\mapsto\omega(z,E,\mathcal{U}_k)\) is
	nonnegative and harmonic. By Harnack's inequality, if it
	vanishes at one point of \(\mathcal{U}_k\), it vanishes
	identically. Thus the conclusions in \textup{(b)} and
	\textup{(c)} hold for every base point in the basin.
\end{proof}
\section{Declarations}
\noindent\textbf{Funding.} No funding was received for this work.\vspace{1.2mm}

\noindent\textbf{Data Availability Statement.} No datasets were generated or
analysed during the current study. The figures were produced with Python
scripts, which are available from the \chgold{authors} on reasonable request; the
scripts implement the exact membership test of Remark~\ref{rem:membership} and
the inverse branch $G$ of Lemma~\ref{lem:quarter}.\vspace{1.2mm}

\noindent\textbf{Conflict of Interest.} \chgold{The authors declare that they have no conflict of interest.}\vspace{1.2mm}

\noindent\textbf{Author Contribution.} All authors contributed to the results and to the writing of this paper, and \chg{all} have read and approved the final manuscript.



\end{document}